\documentclass[11pt]{amsart}
\usepackage[T1]{fontenc}
\usepackage{lmodern}
\usepackage{amsmath,amssymb,mathtools,mathrsfs}
\usepackage[margin=1in]{geometry}
\usepackage{microtype}
\usepackage[colorlinks=true,linkcolor=blue,citecolor=blue,urlcolor=blue]{hyperref}
\newtheorem{theorem}{Theorem}[section]
\newtheorem{introtheorem}{Theorem}

\newtheorem{proposition}[theorem]{Proposition}
\newtheorem{lemma}[theorem]{Lemma}
\newtheorem{corollary}[theorem]{Corollary}
\theoremstyle{definition}
\newtheorem{definition}[theorem]{Definition}
\theoremstyle{remark}
\newtheorem{remark}[theorem]{Remark}
\newtheorem{example}[theorem]{Example}
\DeclareMathOperator{\Rad}{Rad}
\DeclareMathOperator{\Hom}{Hom}

\DeclareMathOperator{\ran}{ran}
\DeclareMathOperator{\Span}{span}
\newcommand{\C}{\mathbb C}
\newcommand{\A}{\mathcal A}
\newcommand{\HH}{\mathcal H}
\newcommand{\NN}{\mathcal N}
\newcommand{\QQ}{\mathcal Q}

\newcommand{\bM}{\mathbf M}
\newcommand{\bT}{\mathbf T}
\newcommand{\bA}{\mathbf A}
\newcommand{\bC}{\mathbf C}
\newcommand{\norm}[1]{\lVert#1\rVert}

\newcommand{\Falg}{\mathscr{F}_{\mathrm{alg}}}
\newcommand{\Fgeo}{\mathscr{F}_{\mathrm{geo}}}
\newcommand{\Fstr}{\mathscr{F}_{\mathrm{str}}}
\numberwithin{equation}{section}

\title[Intrinsic strong flags and Hermitian extensions]{Intrinsic Strong Flags in Quasi-Free Modules:\\
Realisation, Equivalence, and Hermitian Extensions}
\author{Kui Ji, Shanshan Ji, Gadadhar Misra and Yufang Xie}

\address[K. Ji]{School of Mathematical Sciences, Hebei Normal University, Shijiazhuang, Hebei, 050024, China}
\address[S. Ji]{College of Statistics and Mathematics, Hebei University of Economics and Business, Shijiazhuang, Hebei 050061, China}
\address[G. Misra]{Department of Mathematics, Indian Institute of Technology Gandhinagar, Gujarat 382055, India}
\address[Y. Xie]{School of Mathematical Sciences, Hebei Normal University, Shijiazhuang, Hebei, 050024, China}

\email[K. Ji]{jikui@hebtu.edu.cn, jikuikui@163.com}
\email[S. Ji]{jishanshan15@outlook.com, jishanshan@hueb.edu.cn}
\email[G. Misra]{gadadhar.misra@iitgn.ac.in, gm@isibang.ac.in}
\email[Y. Xie]{xieyufangmath@outlook.com}

\thanks{The first named author was supported by National Natural Science Foundation of China (Grant No. 12371129). The second named author was supported by National Natural Science Foundation of China (Grant No. 12601225). }

\begin{document}
\begin{abstract}
We study strong flags for commuting multiplication tuples on finite-rank
quasi-free Hilbert modules. In the orthogonal splitting of an admissible
extension, the off-diagonal part of the polynomial functional calculus
defines a cocycle. The flag is strong precisely when this cocycle is
nonzero and satisfies a first-order chain rule. We give equivalent
algebraic and geometric criteria for selecting and testing a candidate
flag. When both endpoints have rank one, the Kleinecke--Shirokov theorem
gives unitary rigidity, and the common kernel of the Jacobson radical of
the commutant recovers the unique flag submodule. At higher ranks a
module can admit a strong flag of a prescribed type even when the
radical selects a submodule of a different rank. For a rank-one quotient
and a submodule of rank $n$, we prove unitary rigidity when the localised
coupling maps jointly span the submodule fibre on a nonempty open set.
For any admissible extension, the orthogonal decomposition of the Chern
connection gives a formula for the alternating trace of the three native
curvatures. The formula compares the submodule's native localisation
metric with the metric pulled back along the localised inclusion.
Examples show that this trace can vanish or be nonzero for strong flags.
\end{abstract}

\renewcommand{\subjclassname}{\textup{2020} Mathematics Subject Classification}

\maketitle
\tableofcontents

\section*{Introduction}
The class $\mathcal{F}B_n(\Omega)$ introduced in \cite{JJKM},
for $\Omega\subset\C$, is defined by the existence of an operator
decomposition. The rigidity theorem there shows that an intertwining
unitary preserves the flag. We ask how to recover a flag from the
operator and consider this question for commuting tuples on quasi-free
Hilbert modules \cite{DMQFres,DM}.

Let $\mathcal D\subset\C^d$ be a domain and $\A=\C[z_1,\ldots,z_d]$.
We complete the module of $\C^r$-valued polynomials, with its
pointwise action, in a quasi-free Hilbert norm. For $w\in\mathcal D$, let
$\C_w$ denote the one-dimensional module on which $p$ acts by
$p(w)$. The localisation $\HH\otimes_{\A}\C_w$ is the quotient of
$\HH$ by the closed subspace of functions vanishing at $w$.
Evaluation identifies this fibre with $\C^r$ and the quotient norm
gives it a Hermitian metric. The classes of constant coordinate
vectors give a holomorphic frame. The adjoint of the coordinate
multiplication tuple $\bM$ has eigenvector fibres over
$\Omega=\{\bar w:w\in\mathcal D\}$. The eigenvalue corresponding to the
localisation point $w$ is $\zeta=\bar w$. Section~\ref{sec:foundations} explains
the relation with the Cowen--Douglas class.

An extension $0\to\NN\to\HH\xrightarrow{q}\QQ\to0$ is admissible
of type $(n_1,n_2)$ if $\NN$ and $\QQ$, with their inherited and
quotient norms, are quasi-free of ranks $n_1$ and $n_2$,
respectively, and $\HH$ has rank $n_1+n_2$.

We call a construction \emph{canonical} for the stated data if
equivalences of those data transport its output. Write $\NN_{\bM}$
for the common kernel of the Jacobson radical of the joint
commutant of $\bM$. It determines a canonical
filtration $0\subseteq\NN_{\bM}\subseteq\HH$. A bounded module
similarity conjugates the commutants and their radicals, and
therefore transports this filtration.

In a specified extension, a bounded section of $q$ gives a
cocycle as in \cite{CC}. With the endpoints identified, the
extension class records the coupling modulo the bounded
coboundaries that arise from changing the section, as in
\eqref{eq:section-change}.

The Hilbert metric selects the orthogonal section $q^*$. Its
cocycle is the off-diagonal part of the polynomial functional
calculus. The strong flag condition requires this cocycle to
be nonzero and to satisfy a first-order chain rule. The associated
Hermitian bundle metrics supply the Chern curvatures and the
second fundamental form.

We use \emph{intrinsic} for criteria formulated without a prescribed
flag. The orthogonal section is canonical for the specified
extension with its Hilbert norms. \emph{Realisation} identifies a strong flag
submodule with $\NN_{\bM}$. \emph{Rigidity} means that the
intertwiners under consideration preserve the specified flags.

Three ideas enter the proofs. First, commutator identities and
the Kleinecke--Shirokov theorem give a multivariable version of
the rigidity argument in \cite{JJKM}. For rank-one endpoints,
these identities force the off-diagonal blocks of an intertwining
unitary to vanish. Thus unitary equivalence preserves the strong
flag. Second, we identify the Jacobson radical of the joint
commutant in a strong decomposition with rank-one endpoints.
Its common kernel is precisely the flag submodule. This gives an
intrinsic realisation of the submodule, whose localised image is a
holomorphic subbundle of the localisation bundle of the middle
module. Third, the orthogonal decomposition of the Chern
connection gives the trace formula. The terms involving the
second fundamental form cancel upon taking traces, giving
additivity for the induced subbundle metric and the quotient
metric. Comparing the induced metric with the submodule's native
localisation metric then gives the alternating curvature trace
considered here.

Sections~\ref{sec:intrinsic} and~\ref{sec:comparison} give equivalent
intrinsic criteria at arbitrary endpoint ranks. The algebraic
criterion asks whether $\NN_{\bM}$ is an admissible strong flag
of the prescribed type. The geometric criterion selects a candidate
in the adjoint eigenbundle and tests its admissibility. For a specified admissible
eigenbundle pair $(E,F)$, the curvature of $F$ defines an invertible
map $\mathcal K_F$ (Lemma~\ref{lem:curvature-invertible}). The pair
is strong exactly when the tensor $\Phi_F=\mathcal K_F^{-1}\beta^{\dagger}$
is holomorphic and not identically zero, where $\beta^{\dagger}$ is the adjoint
of the second fundamental form (Theorem~\ref{thm:recognition}).

\begin{introtheorem}[Rank-two equivalence]\label{thm:intro-rank-two}
For a rank-two quasi-free module, the existence of a strong flag
of type $(1,1)$ is equivalent to the algebraic intrinsic condition
on the module and to the geometric intrinsic condition on its
adjoint eigenbundle. In this case the flag submodule is unique
and equals $\NN_{\bM}$. Every unitary intertwiner between two such
modules is block diagonal in their strong decompositions.
\end{introtheorem}

The proof is in Section~\ref{sec:rank-two}.
Theorem~\ref{thm:rigidity} gives a direct eigenbundle proof of rigidity.

\begin{introtheorem}[Rigidity under joint separation]\label{thm:intro-separation}
Let two quasi-free modules have specified strong flags of type
$(n,1)$. For each flag assume that, on a nonempty open subset of
$\mathcal D$, the images of the localised coupling maps from the quotient
fibre to the submodule fibre span the latter at each point.
Every bounded invertible module intertwiner carries one specified
submodule onto the other. Every unitary intertwiner is block
diagonal in the corresponding orthogonal decompositions.
\end{introtheorem}

On the adjoint side, the spanning condition is injectivity of the
joint coupling map on the rank-$n$ eigenfibre. The proof in
Subsection~\ref{rig:one-higher} uses Theorem~\ref{rig:one-higher-theorem}
for tuples with total holomorphic eigenbundles.

For a prescribed type $(n_1,n_2)$, write $\Fstr(n_1,n_2)$ for
the class of quasi-free modules admitting an admissible strong flag
of that type and $\Falg(n_1,n_2)$ for the class satisfying the
algebraic intrinsic condition of that type.

\begin{introtheorem}[Strict inclusion]\label{thm:intro-strict}
The class $\Falg(1,3)$ is a proper subclass of $\Fstr(1,3)$.
There is a rank-four quasi-free module with a strong flag of type
$(1,3)$ for which $\NN_{\bM}$ has rank two.
\end{introtheorem}

Subsection~\ref{subsec:strict-inclusion} constructs this example
from the direct sum of two copies of a rank-two strong flag module.

The \emph{native} localisation metrics $h_{\NN},h_{\HH},h_{\QQ}$
come from the respective Hilbert norms. The \emph{ambient} metric
for a subbundle of the middle localisation bundle is $h_{\HH}$.
The localised inclusion $\Lambda$ pulls it back to
$g_{\NN}=h_{\HH}(\Lambda\,\cdot,\Lambda\,\cdot)$, a second metric
on the submodule localisation bundle. Let $\Lambda_w^{\dagger}$
denote the fibre adjoint with respect to the native metrics and
let $\Theta(h)$ denote Chern curvature for the metric $h$.

\begin{introtheorem}[Alternating curvature trace]\label{thm:intro-trace}
For every admissible quasi-free extension
$0\to\NN\to\HH\to\QQ\to0$, the alternating trace of the native
localisation curvatures is
\[
\begin{aligned}
\mathscr T_{\HH,\NN}
&=\operatorname{tr}\Theta(h_{\NN})-\operatorname{tr}\Theta(h_{\HH})
 +\operatorname{tr}\Theta(h_{\QQ})\\
&=-\bar\partial\partial\log\det(\Lambda_w^{\dagger}\Lambda_w).
\end{aligned}
\]
\end{introtheorem}

The proof in Section~\ref{sec:bott-chern} uses a cancellation
valid for any Hermitian holomorphic extension with the induced
subbundle and quotient metrics. That section also compares the
trace formula with the work on hypersurface quotients and their
resolutions in \cite{DMV,DMVres} and discusses the higher-degree
transgression in \cite{BC}.

\section{Quasi-free modules, localisation, and eigenbundles}
\label{sec:foundations}

Let $\mathcal D\subset\C^d$ be a bounded connected domain, $\A=\C[z_1,\ldots,z_d]$,
and $\Omega=\{\bar w:w\in\mathcal D\}$. We use $z$ for the function
variable in $\mathcal D$, $w$ for the localisation point, and $\zeta$ for
the eigenvalue variable in $\Omega$. We also write $\Omega$ for
the base when an eigenbundle is considered on its own. All bundle
maps cover the identity on the base unless otherwise stated. Module
maps are bounded, and inner products are linear in the first variable.
We write $\dagger$ for fibre adjoints with respect to the specified
Hermitian metrics, and $*$ for Hilbert space adjoints and matrix
conjugate transposes. For a complex coordinate $\xi$, write
$\partial_\xi=\partial/\partial\xi$ and
$\partial_{\bar\xi}=\partial/\partial\bar\xi$.

\begin{definition}\label{def:qf}
A rank-$r$ quasi-free module over $\A$ on $\mathcal D$ is a Hilbert space
of $\C^r$-valued holomorphic functions containing the vector polynomials
as a dense subspace, with bounded coordinate multiplications
$\bM=(M_1,\ldots,M_d)$ and locally uniformly bounded evaluations.
An abstract Hilbert module is quasi-free if it has such a unitary
function representation.
\end{definition}

Equivalently, the space is a completion of the vector polynomials
with bounded coordinate multiplications, in which evaluation is
locally uniformly bounded and separates the vectors of the completion.
These are the polynomial counterparts of the completion conditions in
\cite[Proposition~1]{DMQFres} and \cite{DM}. In the uniform-algebra
formulation, $\A(\mathcal D)$ is the closure in the supremum norm on
$\mathcal D$ of functions holomorphic on a neighbourhood of
$\overline{\mathcal D}$. Its action is required to be bounded with
respect to the supremum norm.
For Hilbert modules over function algebras see \cite{DP}.

\subsection{Localisation and the adjoint eigenbundle}

For a rank-$r$ quasi-free module $\HH$, let
$\operatorname{ev}_w:\HH\to\C^r$ be the evaluation map
$\operatorname{ev}_w(f)=f(w)$ for $w\in\mathcal D$.
For $w\in\mathcal D$ write $\mathscr I_w=(z_1-w_1,\ldots,z_d-w_d)$ and
$\HH_w=\overline{\mathscr I_w\HH}$. The module tensor product with
the evaluation module $\C_w$ is the Hilbert space quotient
\begin{equation}\label{eq:localization}
\mathcal R_w=\HH\otimes_{\A}\C_w\simeq\HH/\HH_w .
\end{equation}

\begin{proposition}\label{prop:localization}
We have $\HH_w=\ker\operatorname{ev}_w$ and $\dim\mathcal R_w=r$.
A module map $V:\widetilde\HH\to\HH$ localises to
\begin{equation}\label{eq:localized-map}
V_w=V\otimes_{\A}I_{\C_w},\qquad V_w[f]=[Vf],\qquad
\|V_w\|\leq\|V\|.
\end{equation}
\end{proposition}
\begin{proof}
Evaluation vanishes on $\HH_w$. Conversely, let $f(w)=0$ and choose
polynomials $p_\nu\to f$ in norm. Bounded evaluation gives
$p_\nu(w)\to0$ in $\C^r$. The map taking $v\in\C^r$ to the constant
function $v$ is linear on a finite-dimensional space, hence bounded
into $\HH$, so the constants $p_\nu(w)$ tend to zero in $\HH$.
Thus $p_\nu-p_\nu(w)\to f$ in norm. Each
$p_\nu-p_\nu(w)$ belongs to $\mathscr I_w\HH$. Constants make
evaluation onto $\C^r$. The module identity gives
$V\widetilde\HH_w\subseteq\HH_w$, and the bound follows from
the quotient norms.
\end{proof}

The classes of the constant coordinate vectors $e_j$ give a global
holomorphic \emph{value frame} of the localisation bundle
$\mathcal E_{\HH}$ over $\mathcal D$. For the reproducing kernel $K$,
the least-norm representative of a value $v$ is
$K(\cdot,w)K(w,w)^{-1}v$. Thus in the value frame
\begin{equation}\label{eq:localization-metric}
h_{\HH}(w)=K(w,w)^{-1},\qquad
\|[f]\|_{\mathcal R_w}^2=f(w)^*K(w,w)^{-1}f(w).
\end{equation}
For the holomorphic structure and the absence of a closed-range
assumption, see \cite[Theorem 2 and p.~556]{DM}. In value frames
the matrix of $V_w$ has columns $(Ve_j)(w)$, where the $e_j$ are
the constant coordinate vectors of the source. Polynomial density
therefore represents $V$ as multiplication by this holomorphic matrix.

The orthogonal complement $\mathcal L_w=\HH_w^\perp$ is the joint
eigenspace of $\bM^*$ at $\zeta=\bar w$. The frame $K(\cdot,w)e_j$
is antiholomorphic on $\mathcal D$, and $K(\cdot,\bar\zeta)e_j$ is
holomorphic for $\zeta\in\Omega$. The fibres are total by faithful evaluation.
The quotient isometry $[f]\mapsto P_{\mathcal L_w}f$ gives
\begin{equation}\label{eq:adjoint-localization}
V_w^{\dagger}=V^*|_{\mathcal L_w}:
\mathcal L_w\longrightarrow\widetilde{\mathcal L}_w .
\end{equation}
At the holomorphic bundle level the pairing
$([f],\bar v)\mapsto\langle f,v\rangle$ identifies the dual
$\mathcal E_{\HH}^{\vee}$ with the conjugate of the antiholomorphic
bundle $\mathcal L$. Its metric in the dual value frame is
$(h_{\HH}^{-1})^{\mathsf T}$.

We use the convention for $B_r(\Omega)$ in
\cite[Section 1]{MP}: the joint eigenspaces have dimension $r$ and
are total, and the joint column $x\mapsto((T_j-\zeta_j I)x)_j$ has closed
range at each $\zeta\in\Omega$. For a quasi-free module, only the
last condition is additional. For $\bT=\bM^*$ it is equivalent,
by the closed-range theorem, to closedness of
$\sum_j(M_j-w_jI)\HH$ for each $w\in\mathcal D$. The geometric arguments use
the holomorphic eigenbundle and totality, both available here
without that condition. For the original one-variable theory see
\cite{CD}, and for the reproducing kernel model see \cite{CS}.

\subsection{Admissible extensions and the orthogonal section}

\begin{definition}\label{def:module-admissible}
An extension $0\to\NN\xrightarrow{\iota}\HH\xrightarrow{q}\QQ\to0$
of a rank-$(n_1+n_2)$ quasi-free module is admissible of type
$(n_1,n_2)$ if the closed submodule $\NN$ with its inherited norm
and $\QQ=\HH/\NN$ with its quotient norm are quasi-free of ranks
$n_1,n_2>0$, respectively.
\end{definition}

The quotient map $q$ has the orthogonal right inverse $s_\perp=q^*$,
which identifies $\QQ$ with $\NN^\perp$. On $\NN\oplus\NN^\perp$,
\begin{equation}\label{eq:module-blocks}
M_j=\begin{pmatrix}A_j&S_j\\0&C_j\end{pmatrix},
\quad A_j=M_j|_{\NN},\quad
C_j=P_{\NN^\perp}M_j|_{\NN^\perp},\quad
S_j=P_{\NN}M_j|_{\NN^\perp}.
\end{equation}
The cocycle of the orthogonal section is given by
\begin{equation}\label{eq:cocycle}
p(\bM)=\begin{pmatrix}p(\bA)&\sigma(p)\\0&p(\bC)\end{pmatrix},
\qquad \sigma(p)=P_{\NN}p(\bM)|_{\NN^\perp}.
\end{equation}
In particular, $\sigma(z_j)=S_j$, $\sigma(1)=0$, and
\begin{equation}\label{eq:leibniz}
\sigma(p_1p_2)=p_1(\bA)\sigma(p_2)+\sigma(p_1)p_2(\bC).
\end{equation}
For any bounded section $s$ of $q$, the cocycle is defined by
$\iota\sigma_s(p)=p(\bM)s-sp(\bC)$. Replacing $s$ by
$s+\iota X$ with $X:\QQ\to\NN$ bounded gives
\begin{equation}\label{eq:section-change}
\sigma_{s+\iota X}(p)=\sigma_s(p)+p(\bA)X-Xp(\bC).
\end{equation}
This is the change-of-section formula in the polynomial category.
For its function-algebra counterpart see
\cite{CC} and \cite[Theorem 2.2]{CCFW}. The strong flag condition
uses the cocycle of $s_\perp$ and requires some $S_j\ne0$ in addition
to the first-order identities of Proposition~\ref{prop:chain}.

Use $\mathcal R_w^{\NN}=\NN/\NN_w$ and
$\mathcal R_w^{\QQ}=\QQ/\QQ_w$ for the endpoint fibres, with
$\NN_w=\overline{\mathscr I_w\NN}$ and
$\QQ_w=\overline{\mathscr I_w\QQ}$.

\begin{proposition}\label{prop:exact-fibres}
An admissible extension localises to an exact holomorphic bundle
sequence, and its localised quotient map is coisometric.
\end{proposition}
\begin{proof}
The sum $\NN+\HH_w$ is closed since $\HH_w$ has finite codimension.
Hence $q(\HH_w)$ is closed, and continuity and
$q(\mathscr I_w\HH)=\mathscr I_w\QQ$ give $q(\HH_w)=\QQ_w$.
The quotient $\QQ/\QQ_w$ identifies isometrically with
$\HH/(\NN+\HH_w)$, so the localised quotient is coisometric.
Its kernel has dimension $n_1$ and is the image of the
$n_1$-dimensional localisation of $\NN$. This proves injectivity of
the localised inclusion. The maps are holomorphic in value frames.
\end{proof}

Since $\NN$ is invariant for each $M_j$, its orthogonal complement is invariant for each $M_j^*$. Placing this invariant summand first, we obtain the following matrix on $\NN^\perp\oplus\NN$.
\begin{equation}\label{eq:rank-reversal}
T_j=M_j^*=\begin{pmatrix}C_j^*&S_j^*\\0&A_j^*\end{pmatrix}.
\end{equation}
The multiplication type $(n_1,n_2)$ lists the submodule first.
In the adjoint eigenbundle sequence
\[
0\longrightarrow E_{\bC^*}\longrightarrow E_{\bM^*}
\longrightarrow E_{\bA^*}\longrightarrow0
\]
the type is $(n_2,n_1)$. At corresponding points $w\in\mathcal D$ and
$\zeta=\bar w\in\Omega$, the metric on the subbundle $E_{\bC^*}$
at $\zeta$ is dual to $h_{\QQ}(w)$. It is both the native and
the induced metric on that subbundle. The quotient metric from
$E_{\bM^*}$ at $\zeta$ is dual to $g_{\NN}(w)$, and the native
metric on the compressed endpoint $E_{\bA^*}$ at $\zeta$ is dual
to $h_{\NN}(w)$.

\section{Intrinsic definitions at arbitrary endpoint ranks}
\label{sec:intrinsic}

\subsection{The algebraic definition}

For a unital Banach algebra $\mathcal C$, its Jacobson radical is
the intersection of its maximal proper left ideals. Write
$r_{\mathcal C}(x)$ for the spectral radius of $x$ in $\mathcal C$.
The equivalent criteria in \cite{BD} are
\begin{equation}\label{eq:radical-criterion}
\begin{split}
x\in\Rad\mathcal C
&\Longleftrightarrow
1-ax\text{ is invertible for every }a\in\mathcal C\\
&\Longleftrightarrow
r_{\mathcal C}(ax)=0\text{ for every }a\in\mathcal C.
\end{split}
\end{equation}
The Jacobson radical is a closed two-sided ideal and contains
every nilpotent two-sided ideal. The algebra is semisimple if
its radical is zero.

For the multiplication tuple of $\HH$, put
\begin{equation}\label{eq:canonical-module}
\mathcal C_{\bM}=\{\bM\}',\qquad
\mathcal J_{\bM}=\Rad\mathcal C_{\bM},\qquad
\NN_{\bM}=\bigcap_{J\in\mathcal J_{\bM}}\ker J.
\end{equation}
The subspace $\NN_{\bM}$ is defined without choosing a flag.
It is closed and hyperinvariant: if $X\in\mathcal C_{\bM}$,
$J\in\mathcal J_{\bM}$, and $x\in\NN_{\bM}$, then
$JXx=0$ because $JX\in\mathcal J_{\bM}$.

\begin{lemma}\label{lem:finite-rank-radical}
For a quasi-free module $\HH$ of finite rank $r>0$,
\[
 \mathcal J_{\bM}^{\,r}=0,\qquad \NN_{\bM}\ne\{0\},\qquad
 \NN_{\bM}=\HH\ \Longleftrightarrow\ \mathcal J_{\bM}=0.
\]
\end{lemma}
\begin{proof}
The map $X\mapsto X_w$ makes the $r$-dimensional space $\mathcal R_w$ a unital $\mathcal
C_{\bM}$-module. Choose a composition series $0=V_0\subsetneq\cdots\subsetneq V_\ell=\mathcal
R_w$. Its length is at most $r$. The Jacobson radical annihilates each simple quotient
$V_k/V_{k-1}$, so $J_w V_k\subseteq V_{k-1}$ for every $J\in\mathcal J_{\bM}$. Thus
$(J_1\cdots J_r)_w=0$ for every $w$ and every choice $J_i\in\mathcal J_{\bM}$. For each
$f\in\HH$, the function $J_1\cdots J_rf$ vanishes at every point by
Proposition~\ref{prop:localization}, so the product is zero. If the
radical is nonzero, choose a nonzero product $J_1\cdots J_k$ of
maximal length. Its range lies in $\NN_{\bM}$ because
$JJ_1\cdots J_k=0$ for every radical element $J$. Finally, the
common kernel equals $\HH$ exactly when every radical operator
is zero.
\end{proof}

Properness and admissibility of the prescribed type must still be
checked in Definition~\ref{def:alg}.

\begin{definition}\label{def:alg}
For arbitrary positive $n_1,n_2$, a rank-$(n_1+n_2)$
quasi-free module belongs to $\Falg(n_1,n_2)$ if
$\NN_{\bM}$ is admissible of type $(n_1,n_2)$ and, for its
orthogonal projection $P_{\bM}$,
\begin{equation}\label{eq:intrinsic-commutators}
[M_i,[M_j,P_{\bM}]]=0\quad\text{for all }i,j,
\qquad [M_j,P_{\bM}]\ne0\quad\text{for some }j.
\end{equation}
\end{definition}

Admissibility ensures that $\NN_{\bM}$ is nonzero and proper.
The commutant determines this subspace, and the Hilbert metric
determines its orthogonal projection. Both are preserved under
unitary equivalence. Bounded similarity also transports
$\NN_{\bM}$, but need not preserve the orthogonal-projection
identities.

\subsection{Geometric admissibility and the Chern connection}

Work now on a connected eigenvalue domain $\Omega$.
Let $E=E_{\bT}$ be a holomorphic Hilbert eigenbundle of finite
rank with total fibres. This includes the bundles arising from
quasi-free modules on the conjugate domain, even without closed
range, and the bundles of tuples in $B_n(\Omega)$.

\begin{definition}\label{def:geoadm}
For a holomorphic subbundle $F\subset E$ of rank $r_1$, put
\[
\mathcal H_F=\overline{\Span}\{F(\zeta):\zeta\in \Omega\}.
\]
The pair $(E,F)$ is admissible of type $(r_1,r_2)$,
$r_1+r_2=\operatorname{rank}E$, if, with
\[
A_j=T_j|_{\mathcal H_F},\qquad
C_j=P_{\mathcal H_F^\perp}T_j|_{\mathcal H_F^\perp},
\]
the restriction has eigenbundle exactly $F$, and $\bC$ has
a holomorphic eigenbundle of rank $r_2$ whose fibres are total
in $\mathcal H_F^\perp$.
In comparisons with the quasi-free module classes we also
require $\bA^*$ and $\bC^*$ to be quasi-free modules on the
conjugate domain. This requirement is included in
admissibility for the geometric intrinsic class below.
\end{definition}

The subspace $\mathcal H_F$ is invariant because it is spanned
by joint eigenvectors. Write
\begin{equation}\label{eq:eigen-blocks}
T_j=\begin{pmatrix}A_j&S_j\\0&C_j\end{pmatrix}
\quad\text{on }\mathcal H_F\oplus\mathcal H_F^\perp.
\end{equation}
For the adjoint pair associated with an admissible quasi-free
extension, $\bT=\bM^*$ and $\mathcal H_F=\NN^\perp$.
The blocks $A_j,S_j,C_j$ in \eqref{eq:eigen-blocks} are then,
respectively, the blocks $C_j^*,S_j^*,A_j^*$ in
\eqref{eq:rank-reversal}, with the starred blocks written in
the multiplication notation of \eqref{eq:module-blocks}.

Projection onto the second summand gives a holomorphic map
$E\to E_{\bC}$ with kernel $F$. Its image has rank $r_2$, so it
identifies $Q=E/F$ holomorphically with $E_{\bC}$. Write $h_Q$
for the quotient metric from $E$ and $h_C$ for the native
metric on $E_{\bC}$ inherited from $\mathcal H_F^\perp$.
The two metrics can differ under this identification.

Write $h_E$ for the metric on $E$ and $h_F$ for the induced
metric on $F$. Give $Q$ its quotient metric $h_Q$. Denote the
corresponding Chern connections by $D_E,D_F,D_Q$. In the smooth
orthogonal splitting we use the convention of
\cite[Chapter V, Theorem 14.3]{Demailly}.
\begin{equation}\label{eq:chern-block}
D_E=\begin{pmatrix}D_F&-\beta^{\dagger}\\ \beta&D_Q\end{pmatrix},
\qquad
\beta\in A^{1,0}(\Omega,\Hom(F,Q)).
\end{equation}
Here $A^{p,q}(\Omega,\Hom(F,Q))$ denotes smooth bundle-valued
forms. If $\beta=\sum_j B_j\,d\zeta_j$ in local frames, then
$\beta^{\dagger}=\sum_j h_F^{-1}B_j^*h_Q\,d\bar \zeta_j$; this is the
metric adjoint on the coefficients, with conjugation of the
differential. Thus the orthogonal lift $\tau_\perp:Q\to E$ satisfies
\[
\bar\partial_E(\tau_\perp c)=-j_F(\beta^{\dagger}c)
\]
for a holomorphic section $c$ of $Q$, where $j_F:F\hookrightarrow E$
is inclusion. The second fundamental form exists for every
holomorphic Hermitian pair; its existence alone is not a flag
condition.

For any Hermitian metric $h$ in a holomorphic frame our convention is
\[
\Theta(h)=\bar\partial(h^{-1}\partial h),\qquad
\operatorname{tr}\Theta(h)=\bar\partial\partial\log\det h.
\]
For a local holomorphic frame $a:\C^{r_1}\to\mathcal H_F$, let
$h=a^*a$ be the matrix of $h_F$. The connection and curvature
coefficients are
\begin{equation}\label{eq:curvature-convention}
\theta_j=h^{-1}\partial_{\zeta_j}h=h^{-1}a^*\partial_{\zeta_j}a,\qquad
\Theta_F=\sum_{j,k}\mathcal K_{j\bar k}\,d\zeta_j\wedge d\bar \zeta_k,
\qquad \mathcal K_{j\bar k}=-\partial_{\bar\zeta_k}\theta_j.
\end{equation}
Define the linear map determined by the curvature of $F$
\begin{equation}\label{eq:curvature-map}
\mathcal K_F:T^{1,0}\Omega\otimes F
 \longrightarrow (T^{0,1}\Omega)^*\otimes F,\qquad
\mathcal K_F(v\otimes u)=\Theta_F(v,\cdot)\,u.
\end{equation}

The relation with the curvature of the ambient bundle can be
read from the smooth orthogonal decomposition. With our
connection convention,
\begin{equation}\label{eq:chern-curvature-blocks}
(\Theta_E)_{11}=\Theta_F-\beta^{\dagger}\wedge\beta,
\qquad
(\Theta_E)_{22}=\Theta_Q-\beta\wedge\beta^{\dagger}.
\end{equation}
Here $\Theta_E=D_E^2$. The first expression is the $(1,1)$
block of the curvature in the smooth orthogonal decomposition
$E\simeq F\oplus Q$; it acts on $F$ and is not, in general,
the curvature of $F$. The indices specify blocks, not
differential-form bidegree. In particular,
$\Theta_F=(\Theta_E)_{11}+\beta^{\dagger}\wedge\beta$.

In terms of the coefficients in \eqref{eq:curvature-convention},
the map $\mathcal K_F$ at $\zeta$ is given by
\[
\mathcal K_F(\zeta)
 \left(\sum_{j=1}^d
       \left.\frac{\partial}{\partial \zeta_j}\right|_\zeta
       \otimes u_j\right)
 =
\sum_{k=1}^d (d\bar \zeta_k)_\zeta\otimes
 \left(\sum_{j=1}^d \mathcal K_{j\bar k}(\zeta)u_j\right),
\qquad u_j\in F_\zeta.
\]
Thus its matrix has $(k,j)$ block $\mathcal K_{j\bar k}(\zeta)$.

\begin{lemma}\label{lem:curvature-invertible}
For an admissible eigenbundle pair, $\mathcal K_F$ is
pointwise invertible.
\end{lemma}
\begin{proof}
Let $P_F(\zeta)$ be the orthogonal projection in $\mathcal H_F$
onto $F(\zeta)$ and put
\[
b_j=(I-P_F)\partial_{\zeta_j}a=\partial_{\zeta_j}a-a\theta_j.
\]
Differentiating the metric gives
\begin{equation}\label{eq:curvature-gram}
\mathcal K_{j\bar k}=-h^{-1}b_k^*b_j.
\end{equation}
Differentiating $(A_i-\zeta_i)a=0$ gives
\[
(A_i-\zeta_i)b_j=\delta_{ij}a.
\]
Consequently $\sum_jb_jv_j=0$ implies $av_i=0$ for every
$i$, and hence all $v_i=0$. The block Gram matrix
$\bigl(\!\bigl(b_k^*b_j\bigr)\!\bigr)_{k,j=1}^{d}$ is therefore positive definite.
In the local coordinates of \eqref{eq:curvature-map},
the $k$th output is $\sum_j\mathcal K_{j\bar k}v_j$.
Equation~\eqref{eq:curvature-gram} now proves invertibility.
\end{proof}

For a general Hermitian holomorphic subbundle the map
$\mathcal K_F$ can be singular; it is zero when $F$ is flat.
The eigenvalue identities in the preceding proof are essential.
Write $\Gamma^\infty(V)$ for the space of smooth sections of a
bundle $V$. For an admissible eigenbundle pair we may therefore define
\begin{equation}\label{eq:symbol-definition}
\Phi_F=\mathcal K_F^{-1}\beta^{\dagger}
\in\Gamma^\infty
 \bigl(T^{1,0}\Omega\otimes\Hom(Q,F)\bigr).
\end{equation}
Here $\mathcal K_F^{-1}$ is applied to the $F$-valued
$(0,1)$-form $\beta^{\dagger}c$ for each $c\in Q$.
In local frames, writing
$\Phi_F(c)=\sum_j\frac{\partial}{\partial\zeta_j}\otimes\Phi_jc$,
the equation is
\begin{equation}\label{eq:curvature-symbol}
(\beta^{\dagger})_{\bar k}=\sum_j\mathcal K_{j\bar k}\Phi_j.
\end{equation}

\subsection{Selecting the subbundle without a chosen flag}

An intrinsic condition on $E$ must select a candidate $F$
before testing \eqref{eq:symbol-definition}.
For this purpose the endomorphism algebra must retain
boundedness in the Hilbert norm.

Use the minimal Hilbert realisation
$J_\zeta:E(\zeta)\to\mathcal H_E$, with
$\overline{\Span}J_\zeta E(\zeta)=\mathcal H_E$.
The Hermitian holomorphic bundle determines this realisation up
to a constant unitary \cite[Theorem 2.2]{CD}. To see this, compare
two realisations in the same local holomorphic frame. Polarising
the fibre Gram matrix gives the inner products of the frame
vectors at pairs of points. Matching these vectors defines an
isometry of their local spans, which are dense by analytic
continuation and minimality. Its unitary extension identifies
the realisations over the whole connected domain by analytic
continuation.

\begin{definition}\label{def:bounded-bundle-algebra}
Let $\mathscr{C}(E)$ be the algebra of holomorphic
endomorphisms $\varphi$ of $E$ for which a finite constant
$c_\varphi$ satisfies
\begin{equation}\label{eq:finite-sum-bound}
\left\|\sum_{\nu=1}^m
 J_{\zeta_\nu}\varphi(\zeta_\nu)v_\nu\right\|
\leq c_\varphi
\left\|\sum_{\nu=1}^mJ_{\zeta_\nu}v_\nu\right\|
\end{equation}
for every finite set of points and fibre vectors.
Define $\|\varphi\|_{\mathscr{C}(E)}$ to be the least admissible value of
$c_\varphi$.
\end{definition}

\begin{lemma}\label{lem:bundle-commutant}
Restriction to the eigenfibres gives an isometric algebra
isomorphism
\[
\{\bT\}'\simeq\mathscr{C}(E_{\bT}).
\]
\end{lemma}
\begin{proof}
A bounded commuting operator preserves the fibres and
restricts to a holomorphic bundle map satisfying
\eqref{eq:finite-sum-bound}.
Conversely, that inequality makes
$\sum_{\nu}J_{\zeta_\nu}v_\nu
\mapsto\sum_{\nu}J_{\zeta_\nu}\varphi(\zeta_\nu)v_\nu$
well defined and bounded on a dense span, hence on
$\mathcal H_E$. It commutes with $T_i$ there because
$T_i J_\zeta v=\zeta_i J_\zeta v$. Totality proves the norm equality
and the asserted inverse correspondence.
\end{proof}

Put $\mathscr{J}(E)=\Rad\mathscr{C}(E)$ and define
\begin{equation}\label{eq:canonical-bundle}
\begin{split}
\mathcal W_E&=
\overline{\Span}
\{J_\zeta \varphi(\zeta)v:
  \varphi\in\mathscr{J}(E),\ \zeta\in \Omega,\ v\in E(\zeta)\},\\
F_{\mathrm{can}}(\zeta)&=
\{v\in E(\zeta):J_\zeta v\in\mathcal W_E\}.
\end{split}
\end{equation}
These intersections form the candidate for the flag subbundle.
Their rank need not be constant; admissibility is required in the
next definition. The algebra $\mathscr{C}(E)$ retains the finite-sum
boundedness condition \eqref{eq:finite-sum-bound}, which is stronger
than pointwise bounds on the fibre maps.
Write $L=\overline{\Span}_{\zeta\in\Omega}\,J_\zeta F_{\mathrm{can}}(\zeta)$. Definition
\eqref{eq:canonical-bundle} gives $J_\zeta F_{\mathrm{can}}(\zeta)=J_\zeta E(\zeta)\cap\mathcal W_E$,
hence $L\subseteq\mathcal W_E$. Each generator $J_\zeta \varphi(\zeta)v$ of $\mathcal W_E$ belongs
to this intersection at its own base point $\zeta$. Taking their closed span gives $\mathcal
W_E\subseteq L$. Thus $\mathcal H_{F_{\mathrm{can}}}=\mathcal W_E$ whenever
$F_{\mathrm{can}}$ is a holomorphic subbundle.

\begin{definition}\label{def:geo}
An eigenbundle $E$ belongs to $\Fgeo(r_1,r_2)$ if
$F_{\mathrm{can}}$ is an admissible holomorphic subbundle
of type $(r_1,r_2)$ for which the following two tensor conditions hold:
\[
\bar\partial\Phi_{F_{\mathrm{can}}}=0,
\qquad
\Phi_{F_{\mathrm{can}}}\not\equiv0.
\]
In the quasi-free comparison, admissibility includes the
endpoint module requirement in Definition~\ref{def:geoadm}.
\end{definition}

Both definitions apply at arbitrary positive endpoint ranks.
The geometric definition uses the Hermitian eigenbundle and the
boundedness condition \eqref{eq:finite-sum-bound}. It first selects
$F_{\mathrm{can}}$ and then tests the resulting pair.

\section{Comparison with the original strong flag condition}
\label{sec:comparison}

\begin{definition}\label{def:strong}
An admissible submodule $\NN\subset\HH$ is a strong flag
submodule if the blocks in \eqref{eq:module-blocks} satisfy
\begin{equation}\label{eq:strong}
A_iS_j=S_jC_i\quad(1\leq i,j\leq d),
\qquad S_j\ne0\quad\text{for some }j.
\end{equation}
Let $\Fstr(n_1,n_2)$ be the class of rank-$(n_1+n_2)$ quasi-free
modules admitting an admissible strong flag of type $(n_1,n_2)$.
The same equations define a strong admissible eigenbundle
pair using \eqref{eq:eigen-blocks}.
\end{definition}

Commutativity alone only gives
$A_iS_j+S_iC_j=A_jS_i+S_jC_i$.
The individual cross-coordinate identities in
\eqref{eq:strong} are the additional strong condition.
In one variable commutativity imposes no corresponding
extra equation, and \eqref{eq:strong} is the usual flag
intertwining relation.
For related one-variable results on strong flag structures and
classification, see \cite{XJ}. We use condition \eqref{eq:strong}
throughout this paper.

\subsection{The double commutator and the functional calculus}

\begin{proposition}\label{prop:alg-comparison}
For all positive endpoint ranks,
\[
\Falg(n_1,n_2)\subseteq\Fstr(n_1,n_2).
\]
More precisely, the algebraic intrinsic condition holds
if and only if the canonical submodule $\NN_{\bM}$ is an
admissible strong flag of the indicated type.
\end{proposition}
\begin{proof}
For the orthogonal projection $P$ onto any invariant
subspace with blocks \eqref{eq:module-blocks},
\[
[M_j,P]=\begin{pmatrix}0&-S_j\\0&0\end{pmatrix},
\qquad
[M_i,[M_j,P]]
=\begin{pmatrix}0&-A_iS_j+S_jC_i\\0&0\end{pmatrix}.
\]
Apply this to $P_{\bM}$.
\end{proof}
We now use the orthogonal-section cocycle introduced in
\eqref{eq:cocycle} to characterise the strong flag condition.

\begin{proposition}\label{prop:chain}
For any admissible extension, the following are equivalent:
\begin{enumerate}
\item $A_iS_j=S_jC_i$ for all $i,j$;
\item for every fixed $p$, $\sigma(p):\QQ\to\NN$ is a
      module map;
\item for every $p\in\A$,
\begin{equation}\label{eq:chain}
\sigma(p)=\sum_{j=1}^d S_j(\partial_{z_j}p)(\bC).
\end{equation}
\end{enumerate}
\end{proposition}
\begin{proof}
Assume (1). Put $D(p)=\sum_j S_j(\partial_{z_j}p)(\bC)$. The product rule and
$p_1(\bA)S_j=S_jp_1(\bC)$ give
$D(p_1p_2)=p_1(\bA)D(p_2)+D(p_1)p_2(\bC)$.
Both $D$ and $\sigma$ vanish on constants and take $z_j$ to $S_j$. Induction on the degree of a monomial and linearity give
$D=\sigma$, which is (3).

Conversely, apply (3) and \eqref{eq:leibniz} to the same monomial $z_i z_j$. They give
\[
 S_i C_j+S_j C_i=\sigma(z_i z_j)=A_i S_j+S_i C_j .
\]
Cancellation yields (1), also for $i=j$. Under (1), each summand of $D(p)$ intertwines every
coordinate, so (3) gives (2). Finally, (2) applied to $p=z_j$ gives (1).
\end{proof}

Under these equivalent hypotheses, each $S_j$ intertwines every coordinate. Equivalently,
$(f_j)_j\mapsto\sum_jS_jf_j$ is a row module map
$\QQ^{\oplus d}\to\NN$. The polynomial-to-operator map
$\sigma$ itself is a cocycle. Since $\sigma(1)=0$, it is
$\A$-linear in its polynomial argument if and only if it vanishes identically.
The zero coupling satisfies all three conditions of Proposition~\ref{prop:chain}.
Definition~\ref{def:strong} additionally requires some $S_j\ne0$.

By \eqref{eq:localized-map}, the strong relations make
$(S_j)_w[f]=[S_jf]$ and $\sigma(p)_w[f]=[\sigma(p)f]$
well defined. Since $(C_i)_w=w_iI$,
\begin{equation}\label{eq:localized-chain}
\sigma(p)_w=\sum_j\partial_{z_j}p(w)(S_j)_w.
\end{equation}
Thus the localised cocycle annihilates $\mathscr I_w^2$
and defines
\[
\mathscr I_w/\mathscr I_w^2
\longrightarrow\Hom(\mathcal R_w^{\QQ},\mathcal R_w^{\NN}),\qquad
[p-p(w)]\longmapsto\sigma(p)_w.
\]
Here $\mathscr I_w^2$ is precisely the set of polynomials
with zero constant and linear Taylor terms at $w$.
The assertion concerns localisation, not vanishing of the
original operator: in one variable
$\sigma((z-w)^2)=2S(C-wI)$ can be nonzero.
The diagonal blocks retain the full polynomial functional
calculus.

\begin{remark}
\label{rem:dmv-jet}
For the jet construction see \cite[Sections 2--3]{DMV}, and for the
geometry of hypersurface quotient resolutions see \cite{DMVres}.
Let $\mathcal M_k$ consist of the functions vanishing to order at least
$k$ along a smooth hypersurface $Z$. In local coordinates $(y,t)$ with
$Z=\{t=0\}$, the quotient $\mathcal M/\mathcal M_2$ records
$(f|_Z,\partial_t f|_Z)$. The product rule gives the action of $p$ on
these coordinates:
\[
J_Zp=\begin{pmatrix}p|_Z&0\\(\partial_t p)|_Z&p|_Z\end{pmatrix}.
\]
The derivative entry belongs to the filtration
$0\to\mathcal M_1/\mathcal M_2\to\mathcal M/\mathcal M_2
\to\mathcal M/\mathcal M_1\to0$ \emph{inside} the quotient.
For $H^2(\mathbb D)/z^2H^2(\mathbb D)$ the classes of $1,z$ are
orthonormal, so this is also the orthogonal block action, with
coupling $1$ for $p=z$. Both endpoints are supported at $0$.
In general a transverse jet frame gives the algebraic formula above.
The strong flag condition of Definition~\ref{def:strong} concerns the
bounded couplings in the Hilbert-space orthogonal splitting and
requires quasi-free endpoints of positive rank on the common domain.

The defining sequence $0\to\mathcal M_k\to\mathcal M
\to\mathcal M/\mathcal M_k\to0$ plays a different role.
If a defining function $t$ belongs to the acting algebra,
$t^k$ annihilates its quotient and acts injectively on its submodule.
Thus every module map $S:\mathcal M/\mathcal M_k\to\mathcal M_k$
satisfies $t^k S v=S(t^k v)=0$ and is zero. This rules out a
nonzero strong coupling for that sequence. Its localised inclusion
enters the curvature comparison in Remark~\ref{rem:dmv-trace}.
\end{remark}

\begin{remark}\label{rem:transport}
Given a unitary module equivalence $U:\widetilde\HH\to\HH$,
define the transported submodule $\NN=U\widetilde\NN$. Then
$U(\widetilde\NN^\perp)=\NN^\perp$ and
\[
\sigma(p)
=U|_{\widetilde\NN}\,\widetilde\sigma(p)\,(U|_{\widetilde\NN^\perp})^*.
\]
This proves preservation of the strong flag property under
transport. Rigidity further identifies $U\widetilde\NN$ with
an independently specified target flag.
\end{remark}

\subsection{The geometric recognition theorem}

\begin{lemma}\label{lem:local-totality}
For a holomorphic Hilbert eigenbundle over a connected domain with total fibres,
the closed linear span of the fibres over every nonempty open
subset is the entire Hilbert space.
\end{lemma}
\begin{proof}
A vector orthogonal to those fibres has zero pairings with
all local holomorphic sections on that open subset.
The identity theorem, continued through the connected
domain, gives zero pairings everywhere. Totality then
forces the vector to be zero.
\end{proof}

\begin{theorem}\label{thm:recognition}
For an admissible eigenbundle pair $(E,F)$ of any type
$(r_1,r_2)$, the blocks \eqref{eq:eigen-blocks} satisfy the
strong flag condition if and only if
\[
\bar\partial\Phi_F=0,\qquad \Phi_F\not\equiv0.
\]
\end{theorem}
\begin{proof}
Use a local frame $a$ for $F=E_{\bA}$ and a local frame $c$
for $E_{\bC}$, identified holomorphically with $Q$.
All quotient adjoints and second fundamental forms use
the quotient metric on $Q$.

Suppose first that the strong identities hold.
Each $S_j$ sends the fibre of $E_{\bC}$ to that of $F$,
so there are holomorphic matrices $\Phi_j$ with
\[
S_jc=a\Phi_j.
\]
Differentiating $(A_i-\zeta_i)a=0$ shows that
\begin{equation}\label{eq:adapted-frame}
\gamma_0=\binom a0,\qquad
\gamma_1=
\binom{-\sum_j(\partial_{\zeta_j}a)\Phi_j}{c}
\end{equation}
form a holomorphic frame of $E$.
With $b_j=\partial_{\zeta_j}a-a\theta_j$ as before, the orthogonal
lift of the quotient frame is
\begin{equation}\label{eq:orthogonal-lift}
\tau_\perp c=
\binom{-\sum_jb_j\Phi_j}{c}
=\gamma_1+\gamma_0\sum_j\theta_j\Phi_j.
\end{equation}
Taking $\bar\partial$ gives
\[
\bar\partial(\tau_\perp c)
=a\sum_j(\bar\partial\theta_j)\Phi_j
=-a\beta^{\dagger}.
\]
By \eqref{eq:curvature-convention},
$(\beta^{\dagger})_{\bar k}=\sum_j\mathcal K_{j\bar k}\Phi_j$.
Uniqueness in Lemma~\ref{lem:curvature-invertible}
identifies these holomorphic matrices with the coefficients
of $\Phi_F$.
Totality of the quotient eigenvectors shows that
$\Phi_F\equiv0$ if and only if all $S_j=0$.

Conversely, suppose the coefficients $\Phi_j$ of
$\Phi_F$ are holomorphic.
Regard $b_j$ as an ambient Hilbert-space-valued map into
$\mathcal H_F\subset\mathcal H_E$, and define
\[
v=\tau_\perp c+\sum_j b_j\Phi_j.
\]
Because $\bar\partial b_j=-a\,\bar\partial\theta_j$,
equation \eqref{eq:curvature-symbol} gives
$\bar\partial v=0$ as an ambient Hilbert-space-valued
function. Also $a(\zeta)^*v(\zeta)=0$: both summands defining $v$
are orthogonal to $F(\zeta)$.

Polarisation of this diagonal identity for the holomorphic
maps $a$ and $v$ gives $a(\zeta')^*v(\zeta)=0$ on the product of a
smaller coordinate neighbourhood with itself.
Lemma~\ref{lem:local-totality}, applied to $F$ in
$\mathcal H_F$, therefore shows that
$v(\zeta)\in\mathcal H_F^\perp$.
Let $P$ denote the Hilbert-space projection onto the fixed summand $\mathcal
H_F^\perp$. In the quotient-frame identification, $P(\tau_\perp c)=(0,c)^{\mathsf T}$, since
$\tau_\perp c$ represents $c$ modulo $\mathcal H_F$. Also $P b_j=0$. Hence $Pv=(0,c)^{\mathsf
T}$. The preceding polarisation argument gives $Pv=v$, so $v=(0,c)^{\mathsf T}$. Since
$\tau_\perp c\in E(\zeta)$,
\[
(T_i-\zeta_i)v
=\sum_j(T_i-\zeta_i)b_j\Phi_j
=a\Phi_i.
\]
In the block decomposition \eqref{eq:eigen-blocks}, this
says $S_ic=a\Phi_i$. Thus $S_i$ sends every quotient
eigenvector into the corresponding fibre of $F$.
On these eigenvectors,
$A_kS_i=S_iC_k$ for every $k$; local totality and
boundedness extend the identities to the whole endpoint
Hilbert space.
Nonvanishing of $\Phi_F$ is exactly nonvanishing of
some coupling, as above.
\end{proof}

\begin{remark}
For an admissible pair, the operators $S_j$ are bounded blocks
of the given tuple. The proof identifies their action on the
fibres. Starting instead with arbitrary holomorphic matrices
$\Phi_j$ would require a separate boundedness argument.
\end{remark}

For an admissible strong pair, taking the Gram matrix of the
orthogonal lift in \eqref{eq:orthogonal-lift} gives, in the frame $c$,
\begin{equation}\label{eq:quotient-metric}
h_Q=c^*c+\sum_{i,j}\Phi_i^*b_i^*b_j\Phi_j.
\end{equation}
The second term measures the difference between the quotient
metric and the native metric $c^*c$ of the compressed endpoint.
The tensor $\Phi_F$ has a tangent factor, while the second
fundamental form $\beta$ has a cotangent factor. They are related
by the curvature map \eqref{eq:curvature-map}.
Section~\ref{sec:hermitian-equivalence} explains their roles in
holomorphic and Hermitian extension theory.

\subsection{Comparison of the two intrinsic definitions}

\begin{theorem}\label{thm:all-rank-comparison}
Let $\HH$ be quasi-free with multiplication tuple $\bM$,
and let $E=E_{\bM^*}$ on $\Omega$.
For all positive $n_1,n_2$,
\[
\HH\in\Falg(n_1,n_2)
\quad\Longleftrightarrow\quad
E\in\Fgeo(n_2,n_1).
\]
Either condition implies
$\HH\in\Fstr(n_1,n_2)$.
The last implication is strict in general, already for $(n_1,n_2)=(1,3)$, as shown in
Section~\ref{sec:higher}.
\end{theorem}
\begin{proof}
Adjunction is a conjugate-linear algebra anti-isomorphism
between the two joint commutants and preserves their
radicals. Lemma~\ref{lem:bundle-commutant} and totality
identify the space in \eqref{eq:canonical-bundle} with
the closed span of the radical ranges for $\bM^*$.
Consequently
\begin{equation}\label{eq:dual-canonical-spaces}
\mathcal W_E
=\overline{\Span}\{\ran J:J\in\Rad\{\bM^*\}'\}
=\NN_{\bM}^{\perp}.
\end{equation}

If $\NN_{\bM}$ is module-admissible, the corresponding
eigenbundle pair on $\NN_{\bM}^{\perp}$ is admissible of
the reversed type and its fibres span that whole space.
Conversely, let the canonical pair be geometrically admissible. The span identity
following \eqref{eq:canonical-bundle} and \eqref{eq:dual-canonical-spaces} give $\mathcal
H_{F_{\mathrm{can}}}=\mathcal W_E=\NN_{\bM}^{\perp}$. On taking adjoints, its restriction and
compression therefore give the quotient by $\NN_{\bM}$ and the restriction to $\NN_{\bM}$,
respectively. The endpoint clause in Definition~\ref{def:geoadm} gives quasi-freeness and the
required reversed ranks, so $\NN_{\bM}$ is module-admissible.
In the two corresponding block decompositions the
strong equations are adjoints of one another.
Proposition~\ref{prop:alg-comparison} and
Theorem~\ref{thm:recognition} prove the equivalence and
the final inclusion.
\end{proof}

Thus the algebraic and geometric intrinsic conditions agree at
arbitrary ranks. In the next section we prove the reverse inclusion
$\Fstr(1,1)\subseteq\Falg(1,1)$, obtaining equivalence with the
strong flag condition for rank-one endpoints.

\section{Rank-two realisation and rigidity with a rank-one endpoint}
\label{sec:rank-two}

We first assume that both endpoints have rank one and may be fixed
arbitrarily. Subsection~\ref{rig:one-higher} allows the second
adjoint endpoint to have rank $n$.

\subsection{The rank-one and commutator facts}

\begin{lemma}
\label{lem:total-invariant-lines}
Let $\mathcal C$ be a unital norm-closed operator algebra on a
Hilbert space. Suppose a family of one-dimensional subspaces is
invariant under every member of $\mathcal C$ and has dense linear
span. Then $\mathcal C$ has no nonzero quasinilpotent element;
in particular, $\Rad\mathcal C=0$.
\end{lemma}
\begin{proof}
For a nonzero vector $v$ in one of the lines, write $Rv=\alpha v$.
If $R$ is quasinilpotent, then $|\alpha|^n\le\|R^n\|$ gives
$\alpha=0$. Density gives $R=0$. Every radical element is
quasinilpotent, proving the last assertion.
\end{proof}

\begin{lemma}\label{lem:rank-one-module}
For rank-one quasi-free modules on a connected domain:
\begin{enumerate}
\item a nonzero bounded module map is injective;
\item a quasinilpotent element of the joint commutant is zero.
\end{enumerate}
\end{lemma}
\begin{proof}
In scalar function representations, a module map
$V:\mathcal X\to\mathcal Y$ satisfies $Vp=p\varphi$ on
polynomials, where $\varphi=V1$. Polynomial approximation
and bounded evaluations give $(Vf)(w)=\varphi(w)f(w)$ for
all $f$. If $V\ne0$, then $\varphi\not\equiv0$;
the identity theorem gives injectivity.
The kernel lines are invariant for the adjoints of all module
endomorphisms and together have dense span. Apply
Lemma~\ref{lem:total-invariant-lines} to this adjoint algebra to
obtain the second assertion.
\end{proof}

\begin{lemma}\label{lem:rank-one-eigen}
For bounded tuples with rank-one holomorphic eigenbundles
and total fibres on a common connected domain:
\begin{enumerate}
\item a quasinilpotent element of the joint commutant is zero;
\item a nonzero bounded joint intertwiner has dense range.
\end{enumerate}
\end{lemma}
\begin{proof}
The eigenlines are invariant under the joint commutant and have
dense span. Lemma~\ref{lem:total-invariant-lines} proves (1).

An intertwiner $V$ maps source eigenlines into target
eigenlines. If it is nonzero, totality gives a point
where the fibre map is nonzero. In local holomorphic
frames it is multiplication by a holomorphic scalar
which is nonzero on a smaller open set. Its range
therefore contains every target eigenline on that open set.
If $V^*x=0$, then $x$ is orthogonal to these eigenlines, so
Lemma~\ref{lem:local-totality} gives $x=0$. Since
$(\operatorname{ran}V)^\perp=\ker V^*$, the range of $V$ is dense.
\end{proof}

\begin{lemma}\label{lem:ks}
If $B,V$ are bounded operators and $[B,[B,V]]=0$, then
$[B,V]$ is quasinilpotent.
\end{lemma}
\begin{proof}
Put $\delta(X)=BX-XB$ and $R=\delta(V)$.
Since $\delta^2(V)=0$, the Leibniz rule gives
$\delta^n(V^n)=n!R^n$: every surviving term differentiates
each of the $n$ factors exactly once. Hence
\[
\norm{R^n}\leq\frac{\norm{\delta}^n\norm V^n}{n!},
\]
whose $n$th root tends to zero.
This is the Kleinecke--Shirokov theorem \cite{Kleinecke,Shirokov}.
\end{proof}

\subsection{Realisation from the commutant}

\begin{theorem}\label{thm:realisation}
Let $\HH$ be a rank-two quasi-free module, and let $\NN$ be an
admissible strong flag submodule such that both $\NN$ and $\HH/\NN$
have rank one.
Every operator in $\mathcal C_{\bM}$ is upper triangular
relative to $\NN\oplus\NN^\perp$, and
\begin{equation}\label{eq:rank-two-radical}
\mathcal J_{\bM}=
\left\{
\begin{pmatrix}0&Z\\0&0\end{pmatrix}:
A_iZ=ZC_i\text{ for every }i
\right\}.
\end{equation}
In particular,
\[
\mathcal J_{\bM}^2=0,\qquad
\NN=\NN_{\bM}.
\]
Thus every admissible rank-two strong flag has the same
canonical realisation.
\end{theorem}
\begin{proof}
Write
$X=\left(\begin{smallmatrix}R&Z\\Y&W\end{smallmatrix}\right)
\in\mathcal C_{\bM}$.
Its lower block equations give
\[
C_iY=YA_i,\qquad [C_j,W]=YS_j.
\]
The strong identities imply that $YS_j$ commutes with
every $C_i$:
$C_iYS_j=YA_iS_j=YS_jC_i$.
Lemma~\ref{lem:ks} makes $YS_j$ quasinilpotent, and
Lemma~\ref{lem:rank-one-module} gives $YS_j=0$.
If $Y\ne0$, it is an injective module map and would
force every $S_j=0$, a contradiction. Hence $Y=0$.

The strictly upper triangular part of the commutant
is now a two-sided square-zero ideal, denoted by $\mathcal I$.
For $J\in\mathcal I$ and $X\in\mathcal C_{\bM}$, we have
$XJ\in\mathcal I$ and $(XJ)^2=0$. Thus $I-XJ$ has inverse
$I+XJ$ in the commutant. Criterion~\eqref{eq:radical-criterion}
shows that $\mathcal I$ lies in the radical. Conversely, a radical element is
quasinilpotent. Its restriction to $\NN$ and induced
operator on the quotient are quasinilpotent, as follows
by applying the power-norm estimate to the diagonal
blocks of its powers. Both vanish by
Lemma~\ref{lem:rank-one-module}. This proves
\eqref{eq:rank-two-radical}.

Choose $j$ with $S_j\ne0$. It is injective, and
$\left(\begin{smallmatrix}0&S_j\\0&0\end{smallmatrix}\right)$
belongs to the radical. Its kernel is
$\NN\oplus\{0\}$. All radical elements annihilate that
subspace, so their common kernel is exactly $\NN$.
Hence every admissible strong flag with rank-one endpoints
has submodule $\NN_{\bM}$.
\end{proof}
\begin{corollary}
\label{cor:isotropy}
Let $\HH$ be a rank-two quasi-free module, and fix
$w_0\in\mathcal D$.
Suppose a family of unitaries normalises $\mathcal C_{\bM}$
and preserves $\HH_{w_0}$.
If the induced operators on $\mathcal R_{w_0}$ have no
common invariant line, then $\HH$ has no strong flag and
is not boundedly similar to a quasi-free module admitting one.
\end{corollary}

\begin{proof}
Suppose that a bounded invertible module map
\[
X:\widetilde{\HH}\longrightarrow\HH
\]
intertwines a tuple $\widetilde{\bM}$ having a strong flag
$\widetilde{\NN}$ with $\bM$. Conjugation transports the radical:
\[
X\mathcal J_{\widetilde{\bM}}X^{-1}=\mathcal J_{\bM}.
\]
Realisation for $\widetilde{\bM}$ gives
$X\widetilde{\NN}=X\NN_{\widetilde{\bM}}=\NN_{\bM}$.
Also $X\widetilde{\HH}_{w_0}=\HH_{w_0}$. Put
$\widetilde{\QQ}=\widetilde{\HH}/\widetilde{\NN}$.
The quotient map of $\widetilde{\HH}$ induces a surjection
\[
\widetilde{\HH}/\widetilde{\HH}_{w_0}
\longrightarrow
\widetilde{\QQ}\otimes_{\A}\C_{w_0},
\]
whose kernel is
\[
\frac{\widetilde{\NN}+\widetilde{\HH}_{w_0}}
     {\widetilde{\HH}_{w_0}}.
\]
The domain has dimension two and the codomain has dimension
one, so this kernel is a line.
The isomorphism on localisations induced by $X$ maps this kernel
onto the line
\[
\ell=\frac{\NN_{\bM}+\HH_{w_0}}{\HH_{w_0}}.
\]
Every unitary normalising $\mathcal C_{\bM}$ preserves its
radical and therefore its common kernel $\NN_{\bM}$. Since every
unitary in the given family also preserves $\HH_{w_0}$, its
induced operator on $\mathcal R_{w_0}$ preserves $\ell$.
Thus $\ell$ is a common invariant line, contradicting
the hypothesis of the corollary.
\end{proof}

Notice that this argument does not require the transported submodule
\(\NN_{\bM}\) to satisfy the strong flag condition in the original metric.

\begin{proof}[Proof of Theorem~\ref{thm:intro-rank-two}]
Theorem~\ref{thm:realisation} shows that any admissible strong
flag with rank-one endpoints has submodule $\NN_{\bM}$.
Proposition~\ref{prop:alg-comparison} then gives
\begin{equation}\label{eq:main-equivalence}
\Fstr(1,1)=\Falg(1,1).
\end{equation}
The correspondence with $\Fgeo(1,1)$ follows from
Theorem~\ref{thm:all-rank-comparison}. By \eqref{eq:dual-canonical-spaces},
the corresponding line bundle is $F_{\mathrm{can}}$ on
$\NN_{\bM}^{\perp}$. An intertwining unitary transports the
commutant and its radical, hence carries $\NN_{\bM}$ and its
orthogonal complement onto their counterparts. This gives the
block diagonality.
\end{proof}

\subsection{A direct proof of unitary rigidity}

We give a direct proof of unitary rigidity, extending the
commutator argument in \cite[Section 2.7]{JJKM} to commuting
tuples. This proof is independent of the radical formula
\eqref{eq:rank-two-radical}.

\begin{theorem}\label{thm:rigidity}
Suppose two commuting tuples have strong decompositions
\[
T_i=\begin{pmatrix}A_i&S_i\\0&C_i\end{pmatrix},
\qquad
\widetilde T_i=
\begin{pmatrix}\widetilde A_i&\widetilde S_i\\
0&\widetilde C_i\end{pmatrix},
\]
and all four endpoint tuples have rank-one holomorphic
eigenbundles with total fibres on the same connected
domain. Every unitary $U$ satisfying
$T_iU=U\widetilde T_i$ for all $i$ is block diagonal
relative to these decompositions.
\end{theorem}
\begin{proof}
Write $U=\left(\begin{smallmatrix}R&Z\\Y&W\end{smallmatrix}\right)$.
The lower blocks of $T_iU=U\widetilde T_i$ and the
lower-left block of $\widetilde T_iU^*=U^*T_i$ give
\begin{equation}\label{eq:rigidity-blocks}
C_iY=Y\widetilde A_i,\qquad
Y\widetilde S_i=C_iW-W\widetilde C_i,\qquad
\widetilde C_iZ^*=Z^*A_i.
\end{equation}
Choose $j_0,k_0$ with $\widetilde S_{j_0}\ne0$ and $S_{k_0}\ne0$.
The strong relations for these couplings are
\[
\widetilde A_i\widetilde S_{j_0}=\widetilde S_{j_0}\widetilde C_i,
\qquad A_iS_{k_0}=S_{k_0}C_i
\quad(1\le i\le d).
\]
On the second target endpoint put $L_0=Y\widetilde S_{j_0} Z^*S_{k_0}$.
Using \eqref{eq:rigidity-blocks} and the strong flag relation
$A_{j_0}S_{k_0}=S_{k_0}C_{j_0}$, we obtain
\[
\begin{aligned}
L_0&=(C_{j_0}W-W\widetilde C_{j_0})Z^*S_{k_0}\\
 &=C_{j_0}WZ^*S_{k_0}-WZ^*A_{j_0}S_{k_0}\\
 &=[C_{j_0},WZ^*S_{k_0}].
\end{aligned}
\]
For every $i$, the same strong relations and \eqref{eq:rigidity-blocks} give
\[
\begin{aligned}
C_iL_0
 &=Y\widetilde A_i\widetilde S_{j_0} Z^*S_{k_0}\\
 &=Y\widetilde S_{j_0}\widetilde C_i Z^*S_{k_0}\\
 &=Y\widetilde S_{j_0} Z^*A_i S_{k_0}
 =L_0C_i.
\end{aligned}
\]
Thus $L_0$ is quasinilpotent by Lemma~\ref{lem:ks} and lies in the
joint commutant of $\bC$. Lemma~\ref{lem:rank-one-eigen} gives
$L_0=0$.

If $Z\ne0$, then $Z^*$, $\widetilde S_{j_0}$ and $S_{k_0}$ are nonzero
joint intertwiners between rank-one endpoints. Their product
$\widetilde S_{j_0} Z^* S_{k_0}$ has dense range by
Lemma~\ref{lem:rank-one-eigen}, so $L_0=0$ implies $Y=0$.
It follows that at least one off-diagonal block vanishes.

If $Y=0$, unitarity gives $R^*R=I$ and $R^*Z=0$.
The upper-left equation is $A_iR=R\widetilde A_i$.
Thus $R$ is an isometry with dense range by
Lemma~\ref{lem:rank-one-eigen}, so $R$ is unitary and $Z=0$.
If $Z=0$, apply this argument to $U^*$ to obtain $Y=0$.
\end{proof}

\begin{remark}
The theorem applies to any two admissible strong decompositions
with rank-one endpoints. For two such decompositions of the same
tuple, apply it to the identity map, using one
decomposition on the source and the other on the
target. Diagonality implies that their first spaces
are equal. Conversely, uniqueness implies unitary
preservation because a transported flag is again
admissible and strong.

These logical implications do not depend on rank.
The rank-one hypotheses are used to prove rigidity:
a quasinilpotent endomorphism of a rank-one endpoint is zero. A nonzero intertwiner
of rank-one multiplication modules is injective, and a nonzero intertwiner of their adjoint
eigenbundles has dense range, by Lemmas~\ref{lem:rank-one-module}
and~\ref{lem:rank-one-eigen}. Realisation adds the
specific commutant formula for the unique space.
Unitary rigidity alone does not prove that formula.
\end{remark}

On the bundle side, diagonality means that an isometric
holomorphic equivalence sends the specified subbundle
onto the other one, and hence sends its smooth orthogonal
complement onto the other complement. It does not mean
that every matrix in an arbitrary adapted holomorphic
frame is diagonal. The equivalence criteria in
Sections~\ref{sec:extension-equivalence} and
\ref{sec:hermitian-equivalence} use this preservation statement
to pass from marked extensions to unmarked middle objects.
\subsection{One rank-one endpoint and joint fibre separation}
\label{rig:one-higher}

Let $\Omega\subset\mathbb C^d$ be connected and open.
For a commuting tuple $\bA$ on $\mathcal H_{\bA}$, put
\[
E_{\bA}(\zeta)=\bigcap_{j=1}^d\ker(A_j-\zeta_jI).
\]
For the rigidity results below an endpoint of rank $r$ has $r$-dimensional fibres
forming a holomorphic bundle and satisfying
\[
\overline{\operatorname{span}}\{E_{\bA}(\zeta):\zeta\in\Omega\}=\mathcal H_{\bA}.
\]
These are the Cowen--Douglas eigenbundle properties used in the
proofs; closed range is not required. They also hold for adjoints
of finite-rank quasi-free modules on the conjugate domain.

A two-block strong decomposition is
\begin{equation}\label{rig:strong}
T_j=\begin{pmatrix}A_j&S_j\\0&C_j\end{pmatrix},
\qquad
A_iS_j=S_jC_i\quad(1\le i,j\le d),
\end{equation}
on the orthogonal sum $\mathcal H_{\bA}\oplus\mathcal H_{\bC}$,
with commuting endpoint tuples and at least one $S_j\ne0$.
The endpoint ranks are specified in each statement.
The cross-coordinate relations imply that the $T_j$ commute.
A second decomposition carries tildes. We write intertwiners in
the direction $T_jX=X\widetilde T_j$.

\begin{lemma}
\label{rig:triangular-inverse}
Suppose $X=\left(\begin{smallmatrix}R&Z\\0&W\end{smallmatrix}\right)$
is boundedly invertible and intertwines two upper-triangular tuples.
If their first endpoints have the same finite rank and the
eigenbundle properties above, then $R,W$ are invertible and
$X^{-1}$ is upper triangular. If $X$ is unitary, it is block diagonal.
\end{lemma}
\begin{proof}
Invertibility of $X$ implies that $R$ is bounded below. Its
restriction to each source eigenfibre is injective, and hence
onto the target eigenfibre by equality of dimensions.
Its closed range contains all target eigenfibres, so $R$ is
onto and invertible. Factoring the triangular block matrix then
shows that $W$ is invertible and $X^{-1}$ is upper triangular.
For a unitary, $X^{-1}=X^*$, so triangularity of both forces $Z=0$.
\end{proof}

We now assume $\bA$ has rank one and $\bC$ has rank $n$.
The strong relations define holomorphic fibre maps
\[
S_j(\zeta):E_{\bC}(\zeta)\longrightarrow E_{\bA}(\zeta).
\]
Define the joint coupling map
\begin{equation}\label{rig:joint-map}
\mathcal S(\zeta):E_{\bC}(\zeta)\longrightarrow E_{\bA}(\zeta)^{\oplus d},
\qquad
v\longmapsto(S_1v,\ldots,S_dv).
\end{equation}
We require $\mathcal S(\zeta)$ to be injective on some nonempty open
subset of $\Omega$. This is a fibre condition; it does not assert
$\bigcap_j\ker S_j=\{0\}$ on the whole Hilbert space.
It implies $n\le d$.

\begin{theorem}\label{rig:one-higher-theorem}
Let $\bT,\widetilde{\bT}$ have strong decompositions
\eqref{rig:strong}, with both first endpoints of rank one and both
second endpoints of rank $n$. Suppose that $\mathcal S$ and
$\widetilde{\mathcal S}$ are injective on nonempty open subsets
of their common connected domain. If
\[
T_jX=X\widetilde T_j\quad(1\le j\le d)
\]
and $X$ is boundedly invertible, then $X$ and $X^{-1}$ are
upper triangular. In particular, every unitary intertwiner
is block diagonal.
\end{theorem}
\begin{proof}
Write
\[
X=\begin{pmatrix}R&Z\\Y&W\end{pmatrix},
\qquad
X^{-1}=\begin{pmatrix}\widetilde R&\widetilde Z\\
\widetilde Y&\widetilde W\end{pmatrix}.
\]
The intertwining equations give
\[
C_iY=Y\widetilde A_i,\qquad
A_iR-R\widetilde A_i=-S_iY,\qquad
\widetilde C_i\widetilde Y=\widetilde YA_i.
\]
Put $L_i=S_iY$ and $\widetilde L_j=\widetilde S_j\widetilde Y$.
The strong relations imply
\[
A_kL_i=L_i\widetilde A_k,\qquad
\widetilde A_k\widetilde L_j=\widetilde L_jA_k.
\]
Consequently $L_i\widetilde L_j$ belongs to the joint commutant of $\bA$ and
\[
[A_i,R\widetilde L_j]=-L_i\widetilde L_j.
\]
Lemmas~\ref{lem:ks} and \ref{lem:rank-one-eigen} give $L_i\widetilde L_j=0$
for every $i,j$.

If some $\widetilde L_j\ne0$, it has dense range by
Lemma~\ref{lem:rank-one-eigen}, so $L_i=0$ for every $i$.
If no such $\widetilde L_j$ exists, all $\widetilde L_j$ are zero.
Thus either all $S_iY$ vanish or all
$\widetilde S_j\widetilde Y$ vanish.

In the first case, $Y$ sends $E_{\widetilde{\bA}}(\zeta)$ into $E_{\bC}(\zeta)$,
where it is annihilated by $\mathcal S(\zeta)$.
Joint fibre separation gives
$Y E_{\widetilde{\bA}}(\zeta)=0$ on a nonempty open set.
Lemma~\ref{lem:local-totality} yields $Y=0$.
The second case similarly gives $\widetilde Y=0$.
Lemma~\ref{rig:triangular-inverse}, applied to whichever of $X$
and $X^{-1}$ is now upper triangular, proves that both are.
Its last assertion proves unitary diagonality.
\end{proof}

\begin{corollary}\label{rig:commutant}
For a single strong decomposition satisfying the hypotheses of
Theorem~\ref{rig:one-higher-theorem}, every member of its joint
commutant is upper triangular.
\end{corollary}
\begin{proof}
For a commuting block operator with lower-left entry $Y$,
the top-left equation gives $[A_i,R]=-S_iY$.
Each $S_iY$ commutes with all $A_k$.
The commutator lemma and the rank-one assertion give $S_iY=0$.
Joint fibre separation and local totality give $Y=0$.
\end{proof}

\begin{remark}\label{rig:normalization}
For $n=1$, any nonzero coupling is nonzero on a nonempty open
set, so the theorem includes rank-two rigidity.
For $n>1$, joint separation is an additional assumption.

Let $t_1$ be a local holomorphic frame of $E_{\bA}$, and let
$t_2^1,\ldots,t_2^n$ be one of $E_{\bC}$. The relations
$S_it_2^j=\delta_{ij}t_1$ for $1\le i,j\le n$
are sufficient, with any further couplings left unrestricted.
Requiring the same formula for every $i\le d$ makes $S_i=0$
when $i>n$; it is then inconsistent to require all $S_i\ne0$.
More generally, joint injectivity means that an $n\times n$
minor of the fibre coefficient matrix is nonzero locally.
Changing the frame of $E_{\bC}$ normalises the corresponding
$n$ rows. No such normalisation follows from the strong
relations alone.
\end{remark}

\begin{proof}[Proof of Theorem~\ref{thm:intro-separation}]
In quotient-first order the multiplication blocks of each
extension are
\[
M_j=\begin{pmatrix}C_j&0\\S_j&A_j\end{pmatrix},
\qquad A_iS_j=S_jC_i.
\]
The spanning hypothesis says that the localised row map
\[
(\mathcal R_w^{\mathcal Q})^{\oplus d}
\longrightarrow\mathcal R_w^{\mathcal N},\qquad
(v_1,\ldots,v_d)\longmapsto\sum_j(S_j)_wv_j
\]
is surjective at the points under consideration.
Taking adjoints in the displayed order gives
\eqref{eq:rank-reversal}, with adjoint type $(1,n)$.
Under the isometries of \eqref{eq:adjoint-localization}, the
joint fibre map \eqref{rig:joint-map} formed by the $S_j^*$ at
$\zeta=\bar w\in\Omega$ is the adjoint of the displayed row map
at $w\in\mathcal D$. It is injective wherever the row map is
surjective.
For $X:\widetilde\HH\to\HH$, applying
Theorem~\ref{rig:one-higher-theorem} to $X^*$ on the conjugate
domain gives $X^*(\NN^\perp)=\widetilde\NN^\perp$.
Taking annihilators gives $X\widetilde\NN=\NN$. For a unitary
$X$, the orthogonal complements also correspond.
\end{proof}

\section{Examples}
\label{sec:examples}

A strong two-block decomposition gives a nonzero square-zero
operator in the commutant. In one variable, write
\[
T=\begin{pmatrix}A&S\\0&C\end{pmatrix},
\qquad S\ne0,\qquad AS=SC.
\]
Define
\[
N=\begin{pmatrix}0&S\\0&0\end{pmatrix}.
\]
Then $N\ne0$, $N^2=0$, and
\[
TN=\begin{pmatrix}0&AS\\0&0\end{pmatrix}
=\begin{pmatrix}0&SC\\0&0\end{pmatrix}
=NT.
\]
The intertwining relation $AS=SC$ is essential: an arbitrary upper triangular decomposition does not give this conclusion.

The next example uses this obstruction in the Cowen--Douglas
convention to exclude every strong decomposition.

\begin{example}
\label{ex:quadratic-shift}
Let $B$ be the unilateral backward shift on $\ell^2(\mathbb N_0)$,
\[
B(x_0,x_1,x_2,\ldots)=(x_1,x_2,\ldots),
\]
and put
\[
T=B+B^2,\qquad
\Omega=\left\{\zeta\in\C:
                 \left|\zeta+\frac14\right|<\frac1{16}\right\}.
\]
Then $T\in B_2(\Omega)$, but $T$ has no strong flag structure.
Indeed, it is not boundedly similar to any operator
\[
\begin{pmatrix}A&S\\0&C\end{pmatrix},
\qquad S\ne0,\qquad AS=SC.
\]
\end{example}

\begin{proof}
Write $p(\lambda)=\lambda+\lambda^2$. For $\zeta\in\Omega$, the
two roots, counted with multiplicity, of $p(\lambda)=\zeta$ are
\[
\lambda_\pm=-\frac12\pm\sqrt{\zeta+\frac14},
\qquad |\lambda_\pm|<\frac34.
\]
Consequently
\[
T-\zeta I=(B-\lambda_+I)(B-\lambda_-I).
\]
For $|\lambda|<1$, the operator $B-\lambda I$ is onto and
has one-dimensional kernel. Surjectivity follows, for example,
from
\[
B-\lambda I=B(I-\lambda B^*),
\]
since $BB^*=I$ and $I-\lambda B^*$ is invertible.
The product above is therefore onto and has a two-dimensional
kernel, including when the roots coincide.

For $\lambda\in\mathbb D$, set
\[
v_\lambda=(1,\lambda,\lambda^2,\ldots).
\]
Then $Bv_\lambda=\lambda v_\lambda$ and
$Tv_\lambda=p(\lambda)v_\lambda$. If
$|\lambda+\tfrac12|<\tfrac14$, then $p(\lambda)\in\Omega$.
The vectors $v_\lambda$ over this open set span a dense
subspace, by the identity theorem. Thus the eigenspaces of
$T$ over $\Omega$ are total, proving $T\in B_2(\Omega)$.

We next apply Lemma~\ref{lem:total-invariant-lines} to the
commutant of $T$. For
\[
\Pi_+=\{\lambda\in\mathbb D:\operatorname{Re}\lambda>0\},
\]
the other root of $p(\xi)=p(\lambda)$ is $\mu=-1-\lambda$,
and $|\mu|>1$. Thus $B-\mu I$ is invertible and
\[
\ker(T-p(\lambda)I)=\C v_\lambda\qquad(\lambda\in\Pi_+).
\]
Every operator commuting with $T$ preserves these lines.
Their span is dense by the identity theorem, so the commutant
has no nonzero quasinilpotent element. In particular, it contains
no nonzero square-zero operator and its Jacobson radical is zero.

Finally, a strong flag representation would produce the nonzero
square-zero operator
\[
N_0=\begin{pmatrix}0&S\\0&0\end{pmatrix}
\]
in the commutant, because $AS=SC$. An invertible similarity
would transport $N_0$ to a nonzero square-zero operator
commuting with $T$, contradicting the preceding argument.
\end{proof}

\subsection{A disc family with scalar endpoints}
\label{ex:disc-strong-model}

For $a>0$ let $\HH(k_a)$ be the space on $\mathbb D$ with
kernel $k_a(z,w)=(1-z\bar w)^{-a}$, and let $W_a$ be multiplication
by $z$. The monomial norms are
$\|z^n\|_a^2=n!/(a)_n$, where $(a)_n$ is the rising factorial.
Thus $W_a$ is bounded and the inclusion $I_{a,a+b}:\HH(k_a)\to
\HH(k_{a+b})$ is contractive for $a,b>0$.
For $u>0$ endow the range of
\[
\Psi_u(f,g)=(f,g-u f'),\qquad
(f,g)\in\HH(k_a)\oplus\HH(k_{a+b}),
\]
with the transported norm. The map is injective and Cauchy's
formula gives locally bounded derivative evaluations. Every
vector polynomial $(p_1,p_2)$ is the image of $(p_1,p_2+up_1')$, so vector
polynomials are dense. The product rule gives
\begin{equation}\label{eq:disc-forward}
\Psi_u^{-1}M_z\Psi_u
=\begin{pmatrix}W_a&0\\uI_{a,a+b}&W_{a+b}\end{pmatrix}.
\end{equation}
This is a rank-two quasi-free module. Its submodule is the image of
the second summand and its quotient is $\HH(k_a)$. The relation
$W_{a+b}I_{a,a+b}=I_{a,a+b}W_a$ makes this a strong flag. We use $b=2,3$ in
Section~\ref{sec:bott-chern} to compare traces. In the terminology
of \cite{JJM}, $b$ is the valency of the corresponding adjoint flag.

\subsection{A weighted curvature kernel on the ball}
\label{ex:weighted-bergman-metric}

On $\mathbb B_2$ put $\chi(z,w)=z^{\mathsf T}\bar w$,
$\Delta(z,w)=1-\chi(z,w)$ and $k_t=\Delta^{-t}$, $t>0$, with
the branch equal to $1$ at $\Delta=1$. Its power series in $\chi$ gives the scalar
module $\HH(k_t)$ with dense polynomials and squared
multiplication weights $(\nu_j+1)/(t+|\nu|)$, which are bounded.
The mixed derivative matrix of $\log k_1$ is given by
\begin{equation}\label{eq:example-Gt}
\Xi=\bigl(\!\bigl(\partial_{z_i}\partial_{\bar w_j}\log k_1\bigr)\!\bigr)_{i,j=1}^{2}
=\frac{I_2}{\Delta}+\frac{\bar w z^{\mathsf T}}{\Delta^2},
\qquad G_t=k_t\Xi .
\end{equation}
The normalised Bergman kernel of $\mathbb B_2$ is $k_3=\Delta^{-3}$.
Since $\log k_3=3\log k_1$ and $k_3^{t/3}=k_t$, we have
\[
G_t=\tfrac13\,k_3^{t/3}
\bigl(\!\bigl(\partial_{z_i}\partial_{\bar w_j}\log k_3\bigr)\!\bigr)_{i,j=1}^{2}.
\]
Thus $G_t$ is a scalar multiple of the weighted Bergman curvature
kernel from \cite[Section 1 and Proposition 2.3]{GM}.
Multiplication is bounded and vector
polynomials are dense in $\mathcal V_t=\HH(G_t)$ by
\cite[Corollaries 2.4, 2.9 and Proposition 3.4]{GM}, applied with
$k_{t/2}$ for boundedness and with base kernel $k_1$ and exponents
$t/2,t/2$ for polynomial density.
In addition, $\log k_1-\chi$ has a power series with nonnegative
coefficients. Its mixed derivative kernel is $\Xi-I_2\succeq0$,
so $G_t\succeq k_tI_2$. The inequality is an inequality of kernels
and gives the bounded coordinate inclusions
\begin{equation}\label{eq:example-coordinate-inclusions}
I_j:\HH(k_t)\to\mathcal V_t,\qquad I_jf=e_jf .
\end{equation}

\begin{theorem}\label{thm:weighted-bergman-no-flag}
For $t>0$ the rank-two quasi-free module $\mathcal V_t$ has no
admissible strong flag and is not boundedly similar to a quasi-free
module admitting such a flag.
\end{theorem}
\begin{proof}
For $U\in U(2)$, the kernel identity
$G_t(Uz,Uw)=\bar U G_t(z,w)U^{\mathsf T}$ makes
$g(z)\mapsto\bar U g(U^*z)$ unitary. It normalises the joint
commutant because it conjugates coordinate multiplication by an
invertible linear change of coordinates. It preserves the functions
vanishing at zero, and acts on their quotient by $v\mapsto\bar Uv$.
This action on $\C^2$ has no invariant line. Apply
Corollary~\ref{cor:isotropy}.
\end{proof}

\subsection{The first-order ball jet}
\label{ex:rank-three-jet}

For $\varepsilon>0$ let $\HH$ be the transported space of
\[
\Psi_\varepsilon(f,g)=(f,\nabla f+\sqrt\varepsilon g),\qquad
(f,g)\in\HH(k_t)\oplus\mathcal V_t .
\]
In blocks of sizes $1$ and $2$, its kernel is
\begin{equation}\label{eq:example-jet-kernel}
\widehat G_{t,\varepsilon}
=\begin{pmatrix}
k_t & \begin{pmatrix}\partial_{\bar w_1} k_t & \partial_{\bar w_2} k_t\end{pmatrix}\\[3pt]
\begin{pmatrix}\partial_{z_1} k_t\\ \partial_{z_2} k_t\end{pmatrix}
& \bigl(\!\bigl(\partial_{z_i}\partial_{\bar w_j} k_t\bigr)\!\bigr)_{i,j=1}^{2}+\varepsilon G_t
\end{pmatrix}.
\end{equation}
See \cite[Section 1.2, equation (3.10), and Theorem 3.9]{GM}
for the general jet construction. Locally bounded derivative
evaluations give the kernel formula, and $\Psi_\varepsilon$ maps polynomial
pairs onto vector polynomials. In the quotient-first order used in
the proof of Theorem~\ref{thm:intro-separation}, with $C_j$ and $A_j$
denoting coordinate
multiplication on $\HH(k_t)$ and $\mathcal V_t$, respectively,
\begin{equation}\label{eq:example-jet-forward-blocks}
\Psi_\varepsilon^{-1}M_{z_j}\Psi_\varepsilon=
\begin{pmatrix}C_j&0\\ S_j&A_j\end{pmatrix},
\qquad S_j=-\varepsilon^{-1/2}I_j.
\end{equation}
All entries are bounded and $A_iS_j=S_jC_i$. Thus $\HH$ is
quasi-free, and $\NN=\Psi_\varepsilon(0\oplus\mathcal V_t)$ gives a
strong flag of type $(2,1)$. The adjoint flag has type $(1,2)$.
The rank-two endpoint admits no further admissible strong flag by
Theorem~\ref{thm:weighted-bergman-no-flag}.

The localised couplings are $(S_j)_w v=-\varepsilon^{-1/2}e_jv$,
so together they span the submodule fibre at every point.
Theorem~\ref{thm:intro-separation} gives preservation of this flag under
unitary equivalence. In this example the submodule can also be
recovered from the radical, as follows.

\begin{proposition}\label{prop:jet-realisation}
For the ball jet above, $\NN=\NN_{\bM}$. The adjoint eigenline
of the flag is $F_{\mathrm{can}}$.
\end{proposition}
\begin{proof}
By applying Corollary~\ref{rig:commutant} to the adjoint tuple,
the multiplication commutant is upper triangular in submodule-first
order. Its strictly upper triangular part is a square-zero ideal
and belongs to the radical. It contains
$\left(\begin{smallmatrix}0&S_j\\0&0\end{smallmatrix}\right)$
in submodule-first order. Since $S_j=-\varepsilon^{-1/2}I_j$
is injective, this block operator has kernel $\NN$. Thus
$\NN_{\bM}\subseteq\NN$.

For the reverse inclusion, localise the restrictions of the
radical operators to $\NN$. At each $w$ their image is an
algebra of operators on $\mathcal R_w^\NN$ whose third power is
zero by Lemma~\ref{lem:finite-rank-radical}, applied to the
rank-three middle module. Its common kernel $\mathcal Z_w$ is nonzero.
Indeed, either the algebra is zero or a nonzero product of
maximal length has range in the common kernel.

We use the unitary action of ball automorphisms to identify $\mathcal Z_w$.
For an automorphism $\varphi$, let $j_\varphi$ be the scalar
factor for $k_t$. Write $V_\varphi$ for the unitary
$f\mapsto j_\varphi(f\circ\varphi)$ on $\HH(k_t)$. The
transformation law of $G_t$ gives the unitary $W_\varphi$ on
$\mathcal V_t$ defined by
$g\mapsto j_\varphi D\varphi^{\mathsf T}(g\circ\varphi)$
\cite[Propositions 6.5--6.6]{GM}. The model map $\Psi_\varepsilon$
transports their direct sum to the unitary
\[
U_\varphi=\Psi_\varepsilon(V_\varphi\oplus W_\varphi)\Psi_\varepsilon^{-1}
\quad\text{on }\HH.
\]
By the product and chain rules,
$\nabla\bigl(j_\varphi(f\circ\varphi)\bigr)
=(\nabla j_\varphi)(f\circ\varphi)
+j_\varphi D\varphi^{\mathsf T}\bigl((\nabla f)\circ\varphi\bigr)$,
so
\[
U_\varphi g=
\begin{pmatrix}
j_\varphi & 0\\
\nabla j_\varphi & j_\varphi D\varphi^{\mathsf T}
\end{pmatrix}(g\circ\varphi),\qquad g\in\HH .
\]
The weight is lower triangular, so $U_\varphi$ preserves $\NN$, and
$U_\varphi M_{z_j}=M_{\varphi_j}U_\varphi$.
Every member of the commutant is a matrix multiplier in value
frames and therefore commutes with these scalar multipliers.
Applying the same argument to $\varphi^{-1}$ shows that the
unitary normalises the commutant and its radical.
It consequently transports $\mathcal Z_w$ between the corresponding
localisation fibres of $\NN$.

At zero the rotations act as $v\mapsto\bar Uv$ on $\mathcal R_0^\NN$.
Irreducibility makes the nonzero invariant subspace $\mathcal Z_0$ the
whole fibre. By transitivity, $\mathcal Z_w=\mathcal R_w^\NN$ everywhere.
Faithful evaluation on $\NN$ now shows that every radical operator
annihilates $\NN$. This proves the equality. On the adjoint side,
\eqref{eq:dual-canonical-spaces} identifies $\mathcal W_E$ with
$\NN^\perp$, so intersection with the eigenfibres gives the
specified eigenline.
\end{proof}

\section{Higher ranks: rigidity criteria and sufficient hypotheses for realisation}
\label{sec:higher}

At arbitrary positive ranks we have proved
\[
\HH\in\Falg(n_1,n_2)
\Longleftrightarrow E_{\bM^*}\in\Fgeo(n_2,n_1),
\qquad
\Falg(n_1,n_2)\subseteq\Fstr(n_1,n_2).
\]
\subsection{Strict inclusion for a prescribed type}
\label{subsec:strict-inclusion}

\begin{proof}[Proof of Theorem~\ref{thm:intro-strict}]
Take the rank-two module $\HH^{(0)}$ of
Subsection~\ref{ex:disc-strong-model} with $a=1$, $b=3$ and $u=1$.
Write $\NN^{(0)},\QQ^{(0)},\bM^{(0)}$ for its submodule, quotient
and multiplication tuple. In $\HH=\HH^{(0)}\oplus\HH^{(0)}$, put
$\bM=\bM^{(0)}\oplus\bM^{(0)}$ and $\NN=\NN^{(0)}\oplus0$. Then
$\HH/\NN\simeq\QQ^{(0)}\oplus\HH^{(0)}$ is quasi-free of rank three. The orthogonal coupling row is $(S_j,0)$, with quotient tuple
$C_i\oplus M_i^{(0)}$. The identity $A_i(S_j,0)=(S_j,0)(C_i\oplus M_i^{(0)})$ and the nonzero
original coupling give $\HH\in\Fstr(1,3)$.

To compute the intrinsic flag, write $\mathcal C_0=\{\bM^{(0)}\}'$ and $\mathcal J_0=\Rad\mathcal
C_0$. The amplified commutant is $M_2(\mathcal C_0)$. By Theorem~\ref{thm:realisation},
$\mathcal J_0^2=0$, so $M_2(\mathcal J_0)$ is a square-zero ideal in the amplified commutant
and lies in its radical. Conversely, let $X=(x_{ij})$ lie in that radical. Multiplication on
the left and right by matrix units shows that the matrix with sole entry $x_{ij}$ in the
$(1,1)$ position lies in the radical. For every $a\in\mathcal C_0$, criterion
\eqref{eq:radical-criterion} makes $\operatorname{diag}(1-ax_{ij},1)$ invertible. Thus
$1-ax_{ij}$ is invertible in $\mathcal C_0$ and $x_{ij}\in\mathcal J_0$. This proves
$\mathcal J_{\bM}=M_2(\mathcal J_0)$.

Testing the radical matrices with a single nonzero entry gives
\[
 (u,v)\in\NN_{\bM}\ \Longleftrightarrow\
 u,v\in\NN_{\bM^{(0)}}=\NN^{(0)} .
\]
The canonical submodule is therefore $\NN^{(0)}\oplus\NN^{(0)}$ and has rank two. Its quotient is
$\QQ^{(0)}\oplus\QQ^{(0)}$, and its couplings $S_j\oplus S_j$ give a strong flag
of type $(2,2)$. Definition~\ref{def:alg} excludes $\HH$ from
$\Falg(1,3)$, proving $\Falg(1,3)\subsetneq\Fstr(1,3)$.
\end{proof}

The middle tuple in this example is reducible. The exchange of the two copies also moves the specified
flag $\NN^{(0)}\oplus 0$. The next two subsections use the adjoint
convention of Subsection~\ref{rig:one-higher}.

\subsection{Rosenblum criteria and the extension interpretation}
\label{rig:rosenblum}

The following criterion permits arbitrary endpoint ranks.
For two first endpoints define
\[
\delta_{\bA,\widetilde{\bA}}(R)
=(A_jR-R\widetilde A_j)_{j=1}^d,\qquad
R\in\mathcal B(\widetilde{\mathcal H}_{\bA},\mathcal H_{\bA}).
\]
Each component is a Rosenblum operator \cite{Rosenblum}.
We use \(\operatorname{ran}\delta_{\bA,\widetilde{\bA}}\) for the
actual range of the tuple map on bounded operators.

\begin{theorem}\label{rig:rosenblum-two}
Let two commuting upper-triangular tuples have corresponding
endpoint ranks $r_1,r_2$ and the standing eigenbundle properties.
Suppose that, for every bounded
$Y:\widetilde{\mathcal H}_{\bA}\to\mathcal H_{\bC}$,
\begin{equation}\label{rig:obstruction}
\left.
\begin{aligned}
C_jY&=Y\widetilde A_j &&(1\le j\le d),\\
(S_jY)_{j=1}^d&\in\operatorname{ran}\delta_{\bA,\widetilde{\bA}}
\end{aligned}
\right\}
\quad\Longrightarrow\quad Y=0.
\end{equation}
Then every bounded intertwiner from $\widetilde{\bT}$ to $\bT$ is
upper triangular. An invertible such intertwiner has triangular
inverse, and a unitary such intertwiner is block diagonal.
\end{theorem}
\begin{proof}
The lower-left and upper-left block equations give the two
premises of \eqref{rig:obstruction}, since the range of
$\delta_{\bA,\widetilde{\bA}}$ is a vector space. Thus the lower-left block vanishes.
Lemma~\ref{rig:triangular-inverse} gives the remaining assertions.
\end{proof}

To express \eqref{rig:obstruction} through extensions, write
\[
p(\bT)=
\begin{pmatrix}p(\bA)&\sigma(p)\\0&p(\bC)\end{pmatrix}.
\]
The map $\sigma$ is the bounded-operator-valued polynomial
cocycle
\[
\sigma(p_1p_2)=p_1(\bA)\sigma(p_2)+\sigma(p_1)p_2(\bC),\qquad \sigma(z_j)=S_j.
\]
If $C_jY=Y\widetilde A_j$ for every $j$, then $p\mapsto\sigma(p)Y$ is a cocycle
for the pullback extension with submodule $\HH_{\bA}$
and quotient $\widetilde{\HH}_{\bA}$. Its class is zero precisely
when there is a bounded $R$ such that
\[
\sigma(p)Y=p(\bA)R-Rp(\widetilde{\bA})\qquad(p\in\A).
\]
It is enough to check this on the generators, by the cocycle
identity. Thus \eqref{rig:obstruction} says that
\[
Y\longmapsto[\sigma(\,\cdot\,)Y]
\]
has zero kernel. In terms of extensions, pullback by a nonzero
endpoint intertwiner cannot admit a bounded module section.
Coboundaries are implemented by bounded operators; the range
of $\delta_{\bA,\widetilde{\bA}}$ need not be closed.

\subsection{Failure of rigidity at higher rank}
\label{rig:counterexample}

Let $\mathbb{K}=H^2(\mathbb D^2)$ and $B_j=M_{z_j}^*$.
On $\mathbb{K}^{\oplus4}$ define
\[
T_j=I_4\otimes B_j+N_j\otimes I_{\mathbb{K}},\qquad
N_1=E_{12}+E_{42},\quad N_2=E_{13}+E_{43}.
\]
Here $E_{ab}$ are the $4\times4$ matrix units.
All products $N_iN_j$ vanish, so $T_1,T_2$ commute.
Relative to the first copy and the remaining three,
\[
A_j=B_j,\qquad
C_j=\begin{pmatrix}
B_j&0&0\\0&B_j&0\\
\delta_{j1}I&\delta_{j2}I&B_j
\end{pmatrix},
\qquad
S_1=(I,0,0),\quad S_2=(0,I,0).
\]
Direct multiplication gives $A_iS_j=S_jC_i$.

For completeness, put
$v_\zeta(z)=((1-\zeta_1z_1)(1-\zeta_2z_2))^{-1}$. Then
$(B_j-\zeta_j)v_\zeta=0$ and
$(B_j-\zeta_j)\partial_{\zeta_i} v_\zeta=\delta_{ij}v_\zeta$.
Holomorphic eigenframes for $\bC$ and $\bT$ are respectively
\[
\begin{pmatrix}v_\zeta\\0\\-\partial_{\zeta_1}v_\zeta\end{pmatrix},
\quad
\begin{pmatrix}0\\v_\zeta\\-\partial_{\zeta_2}v_\zeta\end{pmatrix},
\quad
\begin{pmatrix}0\\0\\v_\zeta\end{pmatrix},
\]
and
\[
\begin{pmatrix}v_\zeta\\0\\0\\0\end{pmatrix},
\quad
\begin{pmatrix}-\partial_{\zeta_1}v_\zeta\\v_\zeta\\0\\-\partial_{\zeta_1}v_\zeta\end{pmatrix},
\quad
\begin{pmatrix}-\partial_{\zeta_2}v_\zeta\\0\\v_\zeta\\-\partial_{\zeta_2}v_\zeta\end{pmatrix},
\quad
\begin{pmatrix}0\\0\\0\\v_\zeta\end{pmatrix}.
\]
Solving the block eigenvalue equations proves that these span
the whole fibres, of ranks three and four. Their fibres are
total: first use the pure first and last vectors, and then
the two remaining vectors. The same argument applies to $\bC$.

The unitary
\[
U(f_1,f_2,f_3,f_4)=(f_4,f_2,f_3,f_1)
\]
commutes with both $T_j$. Indeed, $U=P\otimes I_{\mathbb K}$ with $P$
the permutation exchanging $e_1$ and $e_4$. Each $N_j$ has range
spanned by $e_1+e_4$, which $P$ fixes, and annihilates $e_1$ and
$e_4$, while $P$ fixes $e_2$ and $e_3$. Hence $PN_j=N_j=N_jP$.
It takes the first invariant copy of $\mathbb{K}$ to the fourth,
so it is not diagonal for the displayed $(1,3)$ strong flag.
Joint fibre separation fails: the third displayed $\bC$-section
is annihilated by both $S_1$ and $S_2$.

The adjoint tuple $\bT^*$ has a quasi-free multiplication model.
Set $\mathcal D_N=N_1^*\partial_{z_1}+N_2^*\partial_{z_2}$
on holomorphic vector functions and use $\Psi_N=I-\mathcal D_N$.
Since $\mathcal D_N^2=0$, $\Psi_N^{-1}=I+\mathcal D_N$, and the product rule gives
$\Psi_N T_j^*=M_{z_j}\Psi_N$.
Transporting the Hilbert norm produces a faithful function
space with bounded multiplication and dense vector polynomials:
$\Psi_N$ and its inverse preserve vector polynomials.
The same construction works for $\bC^*$.
The example therefore belongs to the quasi-free setting as well.

The one-variable rigidity theorem for $\mathcal{F}B_n(\Omega)$
\cite[Theorem 3.5]{JJKM} concerns upper-triangular
decompositions with $T_i\in B_1(\Omega)$ and nonzero adjacent
intertwiners $S_{i,i+1}$. It asserts that $T$ and $\widetilde T$
in this class are unitarily equivalent if and only if there are
unitaries $U_i$ between the corresponding diagonal spaces with
\[
T_i U_i=U_i\widetilde T_i,\qquad
S_{ij}U_j=U_i\widetilde S_{ij}\quad(i<j).
\]
Every intertwining unitary has the form $\bigoplus_i U_i$.
In the two-block example above, the second endpoint has rank
three, and the commuting unitary moves the specified first
summand. Thus one rank-one endpoint and the strong relations
alone do not imply unitary rigidity.

The copy corresponding to $e_1-e_4$ reduces both $T_j$.
The example leaves open whether an irreducible tuple can admit two
distinct admissible strong flags of the displayed type $(1,3)$.
One may also ask whether the specified flag is unique when the second
endpoint admits no further admissible strong flag.

\subsection{A general commutant criterion}

\begin{proposition}\label{prop:general-realisation}
Let $\NN$ be an admissible strong flag with arbitrary
finite endpoint ranks. Suppose:
\begin{enumerate}
\item every element of $\mathcal C_{\bM}$ leaves $\NN$
      invariant;
\item $\mathcal C_{\bM}/\mathcal I_{\NN}$ is semisimple,
      where
\[
\mathcal I_{\NN}=
\left\{\begin{pmatrix}0&Z\\0&0\end{pmatrix}:
Z\in\Hom_{\A}(\QQ,\NN)\right\}.
\]
\end{enumerate}
Then $\mathcal J_{\bM}=\mathcal I_{\NN}$ and
\begin{equation}\label{eq:general-kernel}
\NN_{\bM}
=\NN\oplus
\bigcap_{Z\in\Hom_{\A}(\QQ,\NN)}\ker Z.
\end{equation}
Consequently $\NN=\NN_{\bM}$ exactly when these bounded
module maps jointly separate the vectors of $\QQ$.
A sufficient condition is
\begin{equation}\label{eq:joint-separation}
\bigcap_j\ker S_j=\{0\}.
\end{equation}
\end{proposition}
\begin{proof}
The first hypothesis makes $\mathcal I_{\NN}$ a closed
two-sided square-zero ideal. It is therefore contained in the Jacobson
radical. The image of the radical in the semisimple
quotient is zero, giving the reverse inclusion.
Taking common kernels proves \eqref{eq:general-kernel}.
Every $S_j$ is among the module maps in that formula.
\end{proof}

Semisimplicity of the separate endpoint commutants does
not by itself establish the second hypothesis. It is
the quotient of the full commutant that occurs here.
Also, no individual coupling need be injective:
the joint separation condition is sufficient.

\subsection{A criterion from the rank-one argument}

\begin{proposition}\label{prop:mechanism-realisation}
Let an admissible strong flag of arbitrary ranks satisfy:
\begin{enumerate}
\item neither endpoint joint commutant contains a nonzero
      quasinilpotent operator;
\item every nonzero bounded module map $\NN\to\QQ$ is
      injective;
\item $\bigcap_j\ker S_j=\{0\}$.
\end{enumerate}
Then its submodule is $\NN_{\bM}$.
\end{proposition}
\begin{proof}
For a commuting block operator
$X=\left(\begin{smallmatrix}R&Z\\Y&W\end{smallmatrix}\right)$,
the equations used in Theorem~\ref{thm:realisation}
show that $YS_j$ is a quasinilpotent element of the
joint commutant of $\bC$. The first hypothesis gives
$YS_j=0$ for all $j$. The second hypothesis and
nonvanishing of some $S_j$ force $Y=0$.
Thus the full commutant is upper triangular.

Its strictly upper triangular part is a square-zero
ideal. A radical element has quasinilpotent diagonal
blocks, which vanish by the first hypothesis.
The radical is therefore exactly that ideal.
Its common kernel is $\NN$ by the third hypothesis.
\end{proof}

The first hypothesis is stronger than semisimplicity.
The second concerns maps in the direction $\NN\to\QQ$,
the direction of a possible lower-left commuting block.
Both requirements hold for rank-one quasi-free endpoints.
They are explicit additional hypotheses in higher rank,
not consequences of an endpoint having no further flag.

\subsection{Proportional invertible couplings}

There is a different sufficient criterion which permits
quasinilpotent elements in the endpoint commutant.

\begin{lemma}\label{lem:commutator-radical}
For a commuting tuple $\bC$ and
$\mathcal C_{\bC}=\{\bC\}'$,
\[
\mathcal C_{\bC}\cap\ran\delta_{C_j}\subseteq\Rad\mathcal C_{\bC},
\qquad \delta_{C_j}(Z)=C_jZ-ZC_j.
\]
\end{lemma}
\begin{proof}
If $L=[C_j,Z]\in\mathcal C_{\bC}$, then, for each $V\in\mathcal C_{\bC}$,
\[
VL=[C_j,VZ],\qquad [C_j,VL]=0.
\]
Lemma~\ref{lem:ks} makes every $VL$ quasinilpotent.
Its spectral radius in $\mathcal C_{\bC}$ is the same as
its operator spectral radius, by the norm formula
for the radius of powers. Criterion
\eqref{eq:radical-criterion} gives $L\in\Rad\mathcal C_{\bC}$.
\end{proof}

\begin{theorem}\label{thm:proportional}
Suppose an admissible strong flag has
\[
M_j=
\begin{pmatrix}A_j&\alpha_jS\\0&C_j\end{pmatrix},
\qquad A_jS=SC_j,
\]
where $S:\QQ\to\NN$ is boundedly invertible,
the constants $\alpha_j$ are not all zero, and
$\mathcal C_{\bC}=\{C_1,\ldots,C_d\}'$ is semisimple.
Then $\NN=\NN_{\bM}$.
\end{theorem}
\begin{proof}
The bounded invertible map $L=\operatorname{diag}(S,I)$
conjugates the tuple to
\[
M_j^{(0)}=\begin{pmatrix}C_j&\alpha_jI\\0&C_j\end{pmatrix}
\quad\text{on }\QQ\oplus\QQ.
\]
For $X=\left(\begin{smallmatrix}R&Z\\Y&W\end{smallmatrix}\right)$
in its commutant, the equations are
\[
Y\in\mathcal C_{\bC},\qquad
[C_j,R]=-\alpha_jY,\qquad
[C_j,W]=\alpha_jY,\qquad
[C_j,Z]=\alpha_j(R-W).
\]
Choose $j$ with $\alpha_j\ne0$.
Lemma~\ref{lem:commutator-radical} and semisimplicity
give $Y=0$. Hence $R,W\in\mathcal C_{\bC}$, and a second
application gives $R=W$. The remaining equations give
$Z\in\mathcal C_{\bC}$. Thus
\[
\{\bM^{(0)}\}'
=\left\{\begin{pmatrix}R&Z\\0&R\end{pmatrix}:
                R,Z\in\mathcal C_{\bC}\right\}.
\]
Its strictly upper triangular ideal is square-zero,
and its quotient is the semisimple algebra $\mathcal C_{\bC}$.
Therefore its radical consists exactly of
$\left(\begin{smallmatrix}0&Z\\0&0\end{smallmatrix}\right)$,
$Z\in\mathcal C_{\bC}$. Since $I\in\mathcal C_{\bC}$, the common
kernel is $\QQ\oplus\{0\}$. Conjugating back by $L$
proves the assertion.
\end{proof}

In one variable the proportionality requirement is
vacuous: a single invertible coupling and a semisimple
endpoint commutant suffice. In several variables the
displayed proportionality is part of this sufficient
criterion, not part of either intrinsic definition.

\subsection{Admissible complete flags with rank-one successive endpoints}
\label{rig:complete}

\begin{theorem}\label{rig:complete-theorem}
Let $\bT$ and $\widetilde{\bT}$ be commuting $d$-tuples with
upper-triangular block matrices $T_{ab}^{(j)}$ and
$\widetilde T_{ab}^{(j)}$, respectively, relative to orthogonal
decompositions into $k$ summands. Suppose that, for both tuples,
the leading $\ell$-block corner has a holomorphic eigenbundle
of rank $\ell$ with total fibres on the common connected
eigenvalue domain $\Omega$, for $1\le\ell\le k$. Suppose also
that each diagonal tuple has rank one with a holomorphic
eigenbundle and total fibres on $\Omega$. For each adjacent pair
$a,a+1$, assume
\[
T_{aa}^{(i)}T_{a,a+1}^{(j)}
=T_{a,a+1}^{(j)}T_{a+1,a+1}^{(i)}
\qquad(1\le i,j\le d),
\]
with at least one $T_{a,a+1}^{(j)}\ne0$, and similarly for the
tilded tuple. Then every bounded invertible intertwiner and
its inverse are upper triangular, and every unitary intertwiner
is block diagonal.
\end{theorem}

\begin{proof}
Induct on $k$, starting with $k=1$. Choose a nonzero adjacent
coupling $S_a=T_{a,a+1}^{(j_a)}$ for each $a<k$ and set
$D_a=S_a\cdots S_{k-1}$, with $D_k=I$. Define the tilded products
in the same way. These products intertwine the diagonal tuples
and have dense range by Lemma~\ref{lem:rank-one-eigen}.

Let $X$ intertwine $\widetilde{\bT}$ with $\bT$ and set $\widetilde X=X^{-1}$.
If both last rows have a nonzero block below the diagonal, let
$a_0,b_0<k$ be the first such indices for $X,\widetilde X$,
respectively. The $(k,a_0)$ equation for $X$ and the $(k,b_0)$
equation for $\widetilde X$ show that $X_{k,a_0}$ and
$\widetilde X_{k,b_0}$ intertwine the corresponding diagonal tuples.
Hence $L=X_{k,a_0}\widetilde D_{a_0}$ and
$\widetilde L=\widetilde X_{k,b_0}D_{b_0}$ are nonzero intertwiners between
the last diagonal tuples, in opposite directions. At
$i=\widetilde j_{a_0}$, the $(k,a_0+1)$ block equation for $X$,
multiplied on the right by $\widetilde D_{a_0+1}$, gives
\[
L=T_{kk}^{(i)}R-R\widetilde T_{kk}^{(i)},\qquad
R=X_{k,a_0+1}\widetilde D_{a_0+1}.
\]
Thus $L\widetilde L=[T_{kk}^{(i)},R\widetilde L]$ lies in the joint commutant of the
last diagonal tuple. Lemmas~\ref{lem:ks} and~\ref{lem:rank-one-eigen}
give $L\widetilde L=0$, contradicting $L\ne0$ since $\widetilde L$ has dense range.

One of $X,\widetilde X$ is therefore upper triangular relative to the
first $k-1$ summands and the last summand. The rank and totality
hypotheses on the leading corners permit application of
Lemma~\ref{rig:triangular-inverse}, so both are upper triangular
in this two-block decomposition. Their leading blocks are
inverse intertwiners of the leading corners. Induction gives
upper triangularity in all $k$ blocks. If $X$ is unitary,
$\widetilde X=X^*$, so $X$ is block diagonal.
\end{proof}

Applying Theorem~\ref{rig:complete-theorem} to the identity
between two such decompositions of a single tuple shows that
their corresponding summands coincide. The complete flag in
this class is therefore unique and is transported by unitary
equivalence. For a general recursive splitting, preservation
requires realisation or rigidity at each stage. Positive ranks
decrease at each split, so the process terminates. Compare the
atomic decompositions in \cite{JJM}.

\section{Unitary equivalence and the orthogonal cocycle}
\label{sec:extension-equivalence}

For an admissible extension the orthogonal section fixes the cocycle
$\sigma$ of \eqref{eq:cocycle}. A general bounded section changes it
by the coboundary \eqref{eq:section-change}. The orthogonal cocycle
itself controls unitary equivalence. Here a marked extension includes
its specified submodule and quotient maps.

\begin{proposition}\label{thm:unitary-extension-equivalence}
A unitary module map from $\widetilde\HH$ to $\HH$ carrying
$\widetilde\NN$ onto $\NN$ exists if and only if there are endpoint
unitary module maps $U_{\NN}:\widetilde\NN\to\NN$ and
$U_{\QQ}:\widetilde\QQ\to\QQ$ such that
\begin{equation}\label{eq:unitary-cocycle}
S_j=U_{\NN}\widetilde S_jU_{\QQ}^*
\quad(1\le j\le d).
\end{equation}
Equivalently, $\sigma(p)=U_{\NN}\widetilde\sigma(p)U_{\QQ}^*$
for every $p\in\A$.
\end{proposition}
\begin{proof}
A unitary taking $\widetilde\NN$ onto $\NN$ takes their orthogonal
complements onto one another. Its diagonal blocks are endpoint
unitaries and the upper-right block equation is
\eqref{eq:unitary-cocycle}. Conversely these endpoint maps give a
diagonal unitary intertwining all coordinate multiplications.
\end{proof}

The proposition gives a criterion for equivalence of the middle
modules whenever the flags are preserved under intertwining
unitaries. This applies to admissible strong flags with rank-one endpoints by
Theorem~\ref{thm:rigidity} and to strong flags of type $(n,1)$
satisfying joint fibre separation by Theorem~\ref{thm:intro-separation}. It also applies whenever the submodules
are realised by the radical. In those cases no choice of marking
is needed to apply the criterion to the middle modules.

\section{Hermitian extensions and their fundamental forms}
\label{sec:hermitian-equivalence}

We now compare the extension language with the decomposition of
the Chern connection. The bundle sequence is
\begin{equation}\label{eq:geometric-extension}
0\longrightarrow F\xrightarrow{j_F}E
\xrightarrow{\pi}Q\longrightarrow0.
\end{equation}
We use the induced metric on $F$ and the quotient metric $h_Q$ on
$Q$. For an admissible eigenbundle pair, the identification of $Q$
with $E_{\bC}$ lets us compare $h_Q$ with the native metric $h_C$.
The relation with the localisation metrics is given after
\eqref{eq:rank-reversal}.

In the smooth orthogonal splitting $E\simeq F\oplus Q$, the
off-diagonal Dolbeault entry is the extension representative of
the orthogonal lift. By \eqref{eq:chern-block} it is
\begin{equation}\label{eq:alpha-beta}
\alpha_{\tau_\perp}=-\beta^{\dagger},\qquad
\bar\partial_E=
\begin{pmatrix}\bar\partial_F&-\beta^{\dagger}\\0&\bar\partial_Q\end{pmatrix}.
\end{equation}
Changing the lift by $j_F X$, with $X:Q\to F$ smooth, adds
$\bar\partial_{\Hom(Q,F)}X$ to this entry. The module cocycle changes
by \eqref{eq:section-change} under the corresponding change of a
bounded section. The two formulas concern different categories,
since a holomorphic bundle section need not lift to a bounded
module section.

For an admissible strong pair we call $\Phi_F$ the
\emph{holomorphic flag tensor}. By Theorem~\ref{thm:recognition},
\begin{equation}\label{eq:fundamental-form-compatibility}
\beta^{\dagger}=\mathcal K_F\Phi_F,\qquad \bar\partial\Phi_F=0.
\end{equation}
This condition refers to the tensor
$\Phi_F\in\Gamma(T^{1,0}\Omega\otimes\Hom(Q,F))$. The Chern
second fundamental form is an element of
$A^{1,0}(\Omega,\Hom(F,Q))$.

\subsection{Unitary equivalence of Hermitian bundle pairs}

Throughout this section, a holomorphic isometry is a holomorphic
bundle isomorphism over the identity that is unitary on each fibre.

\begin{theorem}\label{thm:hermitian-pair-equivalence}
Two Hermitian holomorphic extensions $(E,F)$ and
$(\widetilde E,\widetilde F)$ are related by a holomorphic isometry
carrying $\widetilde F$ onto $F$ if and only if
there are holomorphic isometries of the induced endpoints
\[
u_F:\widetilde F\longrightarrow F,
\qquad u_Q:\widetilde Q\longrightarrow Q
\]
satisfying
\begin{equation}\label{eq:beta-equivalence}
\beta u_F=u_Q\widetilde\beta.
\end{equation}
For admissible strong pairs, this condition is equivalently
\begin{equation}\label{eq:symbol-equivalence}
\Phi_F u_Q
=(I_{T^{1,0}\Omega}\otimes u_F)\Phi_{\widetilde F}.
\end{equation}
\end{theorem}
\begin{proof}
A holomorphic isometry taking $\widetilde F$ onto $F$ preserves
the orthogonal splitting, the induced and quotient Chern connections,
and their off-diagonal blocks. This proves necessity.
Conversely define the smooth isometry
$u=\operatorname{diag}(u_F,u_Q)$ in the orthogonal splittings.
Taking fibre adjoints in \eqref{eq:beta-equivalence} gives
$\beta^{\dagger} u_Q=u_F\widetilde\beta^{\dagger}$.
Since the endpoint maps are holomorphic,
\eqref{eq:alpha-beta} now gives
$\bar\partial_E u=u\bar\partial_{\widetilde E}$, so $u$ is
holomorphic. Finally $u_F$ intertwines endpoint curvatures and
therefore the maps defined by them. Invertibility of
$\mathcal K_F$ and equation \eqref{eq:fundamental-form-compatibility}
identify \eqref{eq:beta-equivalence} with
\eqref{eq:symbol-equivalence}.
\end{proof}

The endpoint isometries are part of the criterion. The assertion
for Hermitian pairs is general; the strong flag condition gives
the equivalent formulation in terms of $\Phi_F$. When rigidity
or realisation ensures preservation of the subbundle, the same
criterion applies to the middle objects alone.

\subsection{Lifting bundle isometries and comparing metrics}

A holomorphic isometry of Hilbert eigenbundles lifts to a unique
unitary intertwiner. Polarisation of the equality of the Gram
matrices in local frames gives an isometry on the span of the
fibres in a neighbourhood. Local totality extends it to the
Hilbert spaces, and the eigenvalue identities give intertwining.
For the finite-rank function-algebra formulation see
\cite[Theorem 4.2]{ChenQF}. Hence
Theorem~\ref{thm:hermitian-pair-equivalence} applies to the middle
objects under the preservation hypotheses of
Section~\ref{sec:extension-equivalence}.

In the frames of Theorem~\ref{thm:recognition}, let $h_C=c^*c$
be the native metric of the compressed endpoint and let
$H_{\Phi}=\sum_{i,j}\Phi_i^*b_i^*b_j\Phi_j$. Then
\eqref{eq:quotient-metric} says that the quotient metric
from the middle eigenbundle is $h_Q=h_C+H_{\Phi}$.
In \eqref{eq:native-endpoint-first-chern}, the first equality holds
for every admissible pair, and the second uses the strong flag condition
through \eqref{eq:quotient-metric}. Since $\det h_E=
\det h_F\det h_Q$ in adapted frames, the alternating sum of the three native
curvature traces in adjoint endpoint order is
\begin{equation}\label{eq:native-endpoint-first-chern}
\operatorname{tr}\Theta_F-\operatorname{tr}\Theta_E
+\operatorname{tr}\Theta(h_C)
=-\bar\partial\partial\log\frac{\det h_Q}{\det h_C}
=-\bar\partial\partial\log\det(I+h_C^{-1}H_{\Phi}).
\end{equation}
The determinant ratio is independent of the quotient frame. For
an eigenbundle pair obtained from a quasi-free extension, the
dualities following \eqref{eq:rank-reversal} give
\[
\frac{\det h_Q(\zeta)}{\det h_C(\zeta)}
=\frac{\det h_{\NN}(w)}{\det g_{\NN}(w)}
\qquad(w\in\mathcal D,\ \zeta=\bar w).
\]

\section{The alternating curvature trace}
\label{sec:bott-chern}

Let $0\to\NN\xrightarrow{\iota}\HH\xrightarrow{q}\QQ\to0$
be an admissible extension. Write $h_{\NN},h_{\HH},h_{\QQ}$
for the native localisation metrics. By
Proposition~\ref{prop:exact-fibres}, the localised bundle sequence
\begin{equation}\label{eq:qf-trace-sequence}
0\longrightarrow\mathcal E_{\NN}\xrightarrow{\Lambda}
\mathcal E_{\HH}\xrightarrow{q_w}\mathcal E_{\QQ}\longrightarrow0
\end{equation}
is exact and $q_w$ is coisometric. Thus $\mathcal E_{\QQ}$ has
the quotient metric from $\mathcal E_{\HH}$.

Give the image of $\Lambda$ the metric induced by $h_{\HH}$ and
pull it back to $\mathcal E_{\NN}$. The two metrics on
$\mathcal E_{\NN}$ are now its native metric $h_{\NN}$ and
\begin{equation}\label{eq:qf-two-submodule-metrics}
g_{\NN}=h_{\HH}(\Lambda\,\cdot,\Lambda\,\cdot).
\end{equation}
For $f\in\NN$ the squared norms of its class are the infima of
$\|f+v\|^2$ over $v\in\NN_w$ and $v\in\HH_w$, respectively.
Since $\NN_w\subseteq\HH_w$, we have $g_{\NN}\le h_{\NN}$.
The original inclusion is isometric even when this inequality
is strict.

Let $L(w)$ be the matrix of $\Lambda_w$ in holomorphic frames,
and let $L(w)^*$ denote its conjugate transpose. With the metric
matrices in those frames, we have
\begin{equation}\label{eq:qf-pullback-matrix}
g_{\NN}=L^*h_{\HH}L,\qquad
[\Lambda_w^{\dagger}]=h_{\NN}^{-1}L^*h_{\HH},\qquad
[\Lambda_w^{\dagger}\Lambda_w]=h_{\NN}^{-1}g_{\NN}.
\end{equation}
Thus the positive function
\begin{equation}\label{eq:qf-determinant-ratio}
\rho=\frac{\det g_{\NN}}{\det h_{\NN}}
=\det(\Lambda_w^{\dagger}\Lambda_w)
\end{equation}
is independent of the endpoint frame. In an ambient holomorphic
frame adapted to the chosen endpoint frames, the metric has
subbundle block $g_{\NN}$ and Schur complement $h_{\QQ}$.
Its determinant in that frame is $\det g_{\NN}\det h_{\QQ}$.

\begin{proof}[Proof of Theorem~\ref{thm:intro-trace}]
Apply the orthogonal curvature blocks
\eqref{eq:chern-curvature-blocks} to the image of $\Lambda$
and the quotient. The terms containing the second fundamental
form cancel because
$\operatorname{tr}(\beta^{\dagger}\wedge\beta)
=-\operatorname{tr}(\beta\wedge\beta^{\dagger})$.
Transporting the induced subbundle metric by $\Lambda$ gives
\begin{equation}\label{eq:qf-trace-compatible}
\operatorname{tr}\Theta(g_{\NN})-\operatorname{tr}\Theta(h_{\HH})
+\operatorname{tr}\Theta(h_{\QQ})=0.
\end{equation}
Since $\operatorname{tr}\Theta(h)=\bar\partial\partial\log\det h$,
subtracting \eqref{eq:qf-trace-compatible} from the native
alternating trace gives
\begin{equation}\label{eq:qf-trace-native-correction}
\mathscr T_{\HH,\NN}
=-\bar\partial\partial\log\rho
=-\bar\partial\partial\log\det(\Lambda_w^{\dagger}\Lambda_w).
\end{equation}
\end{proof}

An equivalence of marked extensions by a unitary module map
preserves the three native metrics under localisation, hence
preserves $\mathscr T_{\HH,\NN}$. The trace is an invariant of the
middle module in the classes where rigidity or realisation
ensures preservation of the flag.

With the induced and quotient metrics, the determinant line
of a Hermitian holomorphic extension is the isometric tensor
product of the endpoint determinant lines. This accounts for
the exact additivity in degree one. The higher-degree
Bott--Chern transgression concerns the corresponding
identities of refined classes \cite[Propositions 1.4--1.5]{BC}.
The term in \eqref{eq:qf-trace-native-correction} concerns the
two metrics on the submodule localisation bundle. It is zero
precisely when $\log\rho$ is pluriharmonic. If the extension is
equivariant under a transitive action by unitaries, the fibre
endomorphisms in \eqref{eq:qf-determinant-ratio} are unitarily
conjugate and $\rho$ is constant.

\begin{remark}
\label{rem:dmv-trace}
Localised maps in resolutions give geometric invariants of quotient
modules \cite{DMres}. In \cite[Section 4]{DMV} the submodule $\mathcal M_k$
consists of functions vanishing to order at least $k$ on a hypersurface $Z$.
Let $t$ be a local defining function for $Z$. Where division by
$t^k$ gives a rank-one local model for $\mathcal M_k$, the localised
inclusion has entry $t(w)^k$. Its squared norm is $|t(w)|^{2k}\eta(w)$
with $\eta$ smooth and positive. Write $[Z]$ for the current of
integration over $Z$ and set $\kappa=i/(2\pi)$. The divisor
contribution is
\[
-\kappa\bar\partial\partial\log|t|^{2k}=k[Z].
\]
This is the Poincar\'e--Lelong formula \cite[Chapter~III]{Demailly}.
For the curvature expression representing the fundamental class
$[Z]$ of the hypersurface, see
\cite[Equation (4.1)]{DMVres}.
For instance, for the isometric inclusion $H^2\to H^2$,
$f\mapsto z^2f$, the localised inclusion has squared norm $|w|^4$
and loses rank at zero; the same formula gives
$-\kappa\bar\partial\partial\log|w|^4=2[0]$. In
\eqref{eq:qf-trace-sequence} the localised inclusion has constant
rank, so the logarithm in the correction term is smooth. The
first-order action inside a hypersurface jet quotient is
described in Remark~\ref{rem:dmv-jet}.
\end{remark}

\subsection{Trace computations for the disc and ball}

Consider the disc model of Subsection~\ref{ex:disc-strong-model}.
Put $s=1-|w|^2$. The Gram matrix of evaluation after $\Psi_u$
gives the diagonal value of the reproducing kernel
\begin{equation}\label{eq:disc-kernel-diagonal}
K_u(w,w)=
\begin{pmatrix}
s^{-a} & -a u w s^{-a-1}\\
-a u\bar w s^{-a-1} & s^{-a-b}+a u^2(1+a|w|^2)s^{-a-2}
\end{pmatrix}.
\end{equation}
The Schur complement of the upper-left entry is
\[
s^{-a-b}+a u^2s^{-a-2}.
\]
The native submodule metric is $h_{\NN}=s^{a+b}$. In the
value frame $\Lambda_w v=(0,v)^{\mathsf T}$, so the pullback
metric $g_{\NN}$ is the $(2,2)$ entry of $K_u(w,w)^{-1}$,
the reciprocal of this Schur complement.
Consequently,
\begin{equation}\label{eq:disc-trace-ratio}
\rho(w)=\frac{1}{1+a u^2 s^{b-2}}.
\end{equation}
At valency $b=2$, the adjoint $T=M_z^*$ is homogeneous
\cite{KMHom}. For homogeneous operators in
$\mathcal F B_n(\mathbb D)$, the trace of the curvature is the
sum of the curvatures of the rank-one diagonal operators
\cite[Theorem 2.6]{JiXuTrace}. The rank-two case appears in
\cite{JKSX}. In the present model the diagonal operators are
$W_a^*$ and $W_{a+2}^*$. Write $\Theta_T$, $\Theta_{W_a^*}$ and
$\Theta_{W_{a+2}^*}$ for the curvatures of the corresponding
eigenbundles with their native metrics. Since the endpoints are
lines, their curvature traces are the scalar curvatures themselves.
The identity reads
\[
\Theta_{W_a^*}-\operatorname{tr}\Theta_T+\Theta_{W_{a+2}^*}=0.
\]
It is the vanishing of
\eqref{eq:native-endpoint-first-chern}. Indeed,
$g_{\NN}=(1+a u^2)^{-1}h_{\NN}$, so the reciprocal factor on
the adjoint side gives $h_Q=(1+a u^2)h_C$. The metric ratios
are constant, and the alternating trace vanishes in both models.

At valency $b=3$, the coefficient of $dw\wedge d\bar w$ in
the alternating trace at zero is $a u^2/(1+a u^2)$. For fixed
$a>0$ this is strictly increasing in $u>0$, so the trace
distinguishes the positive constant couplings.

For the ball jet of Subsection~\ref{ex:rank-three-jet}, write
$k=k_t$ and let $H=\bigl(\!\bigl(\partial_{z_i}\partial_{\bar w_j} k\bigr)\!\bigr)_{i,j=1}^{2}$ be
the derivative block of \eqref{eq:example-jet-kernel} before
adding $\varepsilon G_t$. Using the column and row in
\eqref{eq:example-jet-kernel}, we obtain
\[
H-\begin{pmatrix}\partial_{z_1} k\\ \partial_{z_2} k\end{pmatrix}
k^{-1}\begin{pmatrix}\partial_{\bar w_1} k&\partial_{\bar w_2} k\end{pmatrix}
=k\bigl(\!\bigl(\partial_{z_i}\partial_{\bar w_j}\log k\bigr)\!\bigr)_{i,j=1}^{2}
=tG_t.
\]
The Schur complement of the jet kernel is therefore $(t+\varepsilon)G_t$.
Using the endpoint coordinate $g$ in $\Psi_\varepsilon(0,g)$, the inclusion
has value matrix $v\mapsto(0,\sqrt\varepsilon v)^{\mathsf T}$. Hence
\[
h_{\NN}=G_t(w,w)^{-1},\qquad
g_{\NN}=\frac{\varepsilon}{t+\varepsilon}h_{\NN},\qquad
\rho=\left(\frac{\varepsilon}{t+\varepsilon}\right)^2.
\]
The exponent is the rank of the submodule in multiplication order.
Again $\mathscr T_{\HH,\NN}=0$, although the inclusion does not
localise isometrically.

\subsubsection*{Acknowledgment} The research reported in this paper was carried out over several years, part of it during the third-named author's visits to Hebei Normal University, Shijiazhuang, China, in November–December 2025 and November 2026. These visits were funded through Professor Kui Ji's projects supported by the National Natural Science Foundation of China (NSFC Grant Nos. 12471123 and 12371129, respectively). The third-named author gratefully acknowledges the warm hospitality of his coauthors during these visits.

\subsubsection*{Generative AI Disclosure} During the preparation of this manuscript, Gadadhar Misra consulted ChatGPT (Astra 6.2) to improve the exposition, ensure uniformity of notation and terminology, and assist in reviewing the clarity and correctness of certain proofs. All mathematical arguments and final text were independently verified by the authors, who take full responsibility for the content of the publication.

\end{document}